\pdfoutput=1
\documentclass[11pt,reqno,twoside]{amsart}
\usepackage[letterpaper,textwidth=6.27in,textheight=9.18in,centering,headsep=17pt,footskip=25pt]{geometry}
\usepackage[T1]{fontenc}
\usepackage{lmodern}
\usepackage{amssymb}
\usepackage{booktabs,microtype}
\usepackage{tikz}
\definecolor{inkK}{HTML}{154A8C}
\definecolor{inkL}{HTML}{D44B12}
\definecolor{inkR}{HTML}{007D73}
\tikzset{
  barrier/.style={line width=1.45pt,line cap=round,line join=round},
  guide/.style={draw=black!75,line width=.65pt,dash pattern=on 2.6pt off 1.8pt},
  frameQ/.style={draw=black,line width=.42pt},
  branch/.style={line width=1.05pt,line cap=round,line join=round}
}
\newcommand{\threeArcPoints}[1]{%
  \coordinate (X) at (.30,1); \coordinate (Y) at (.70,1);
  \coordinate (U) at (.28,.4); \coordinate (V) at (.72,.4);
  \coordinate (T) at (.5,#1);
}
\newcommand{\drawThreeArcs}[1]{%
  \draw[#1,inkK] (A)--(T)--(B);
  \draw[#1,inkL] (C)--(X)--(U);
  \draw[#1,inkR] (D)--(Y)--(V);
}
\usepackage[hidelinks]{hyperref}
\hypersetup{pdftitle={A third component does not reduce the minimum length of an interior barrier for the square},
  pdfauthor={Zehua Li},pdfkeywords={opaque square, opaque set, interior barrier, geometric networks}}
\newtheorem{theorem}{Theorem}[section]
\newtheorem{lemma}[theorem]{Lemma}
\newtheorem{proposition}[theorem]{Proposition}
\newtheorem{corollary}[theorem]{Corollary}
\numberwithin{equation}{section}
\DeclareMathOperator{\conv}{conv}

\DeclareMathOperator{\len}{len}
\newcommand{\Hone}{\mathcal{H}^1}
\newcommand{\R}{\mathbb R}
\newcommand{\arxivref}[1]{\href{https://arxiv.org/abs/#1}{arXiv:#1}}
\title[Interior barriers for the square]{A third component does not reduce the minimum\\
length of an interior barrier for the square}
\author{Zehua Li}
\date{}

\begin{document}
\begin{abstract}
A subset of the unit square is an interior barrier if it meets every line that meets the square. We prove that the least length of such a barrier with at most three components is $(2+\sqrt3)/\sqrt2$, attained by the classical two-component construction. We also characterize all cases of equality. Every minimizer consists of two components of positive length and possibly one isolated point. If all three components are required to have positive length, the infimum is unchanged but is never attained.
\end{abstract}
\maketitle
\vspace{-1.25\baselineskip}

\begin{figure}[!ht]
\centering
\begin{tikzpicture}[x=3.75cm,y=3.75cm,font=\small,line join=round,
  testline/.style={black!75,line width=.7pt,dash pattern=on 3.1pt off 1.8pt},
  piece/.style={line width=1.85pt,line cap=round},
  pics/hit/.style={code={
    \foreach \ink/\thickness in {white/3.25,black/1.55}{
      \draw[\ink,line width=\thickness pt,line cap=round]
        (-2.45pt,-2.45pt)--(2.45pt,2.45pt)
        (2.45pt,-2.45pt)--(-2.45pt,2.45pt);
    }
  }}]
\pgfmathsetmacro{\s}{(3-sqrt(3))/6}
\pgfmathsetmacro{\r}{2-sqrt(3)}
\foreach \i in {0,1}{
 \begin{scope}[xshift=\i*6.5cm]
  \coordinate (A) at (0,0); \coordinate (B) at (1,0);
  \coordinate (C) at (0,1); \coordinate (D) at (1,1);
  \coordinate (S) at (\s,\s); \coordinate (M) at (.5,.5);
  \draw[frameQ] (A) rectangle (D);
  % The same three lines in each panel: y=x+.38, y=1.38-x, y=.12.
  \draw[testline] (-.115,.265)--(.735,1.115);
  \draw[testline] (.265,1.115)--(1.115,.265);
  \draw[testline] (-.145,.12)--(1.145,.12);
  \ifnum\i=0
   \draw[piece,inkK] (A)--(S)--(B) (S)--(C);
   \draw[piece,inkR] (M)--(D);
   \node[above right,inner sep=1.5pt] at (S) {$S$};
   \node[below left,inner sep=1.2pt] at (M) {$M$};
   % CS has equation x=(2-sqrt(3))(1-y), SB has y=(2-sqrt(3))(1-x).
   \pgfmathsetmacro{\leftx}{.62*\r/(1+\r)}
   \pic at (\leftx,{\leftx+.38}) {hit};
   \pic at (.69,.69) {hit};
   \pic at ({1-.12/\r},.12) {hit};
   \pic at (.12,.12) {hit};
   \node[below=13pt] at (.5,0) {(a) Two components, length $\approx 2.639$};
  \else
   \threeArcPoints{.4}
   \drawThreeArcs{piece}
   \node[left,inner sep=2pt] at (U) {$U$};
   \node[right,inner sep=2pt] at (V) {$V$};
   \node[above,inner sep=2pt] at (T) {$T$};
   \pgfmathsetmacro{\leftx}{419/1450}
   \pic at (\leftx,{\leftx+.38}) {hit};
   \pic at ({1-\leftx},{\leftx+.38}) {hit};
   % The lower arms have slopes 4/5 and -4/5.
   \pic at (.15,.12) {hit};
   \pic at (.85,.12) {hit};
   \node[below=13pt] at (.5,0) {(b) Three components, length $\approx 3.081$};
  \fi
  \foreach \p/\pos in {A/below left,B/below right,C/above left,D/above right}
   \node[\pos,inner sep=1.6pt] at (\p) {$\p$};
 \end{scope}
}
\end{tikzpicture}
\caption{Both barriers intercept every line passing through the square. Crosses mark the points at which the illustrated lines encounter the barrier.}\label{example}
\end{figure}
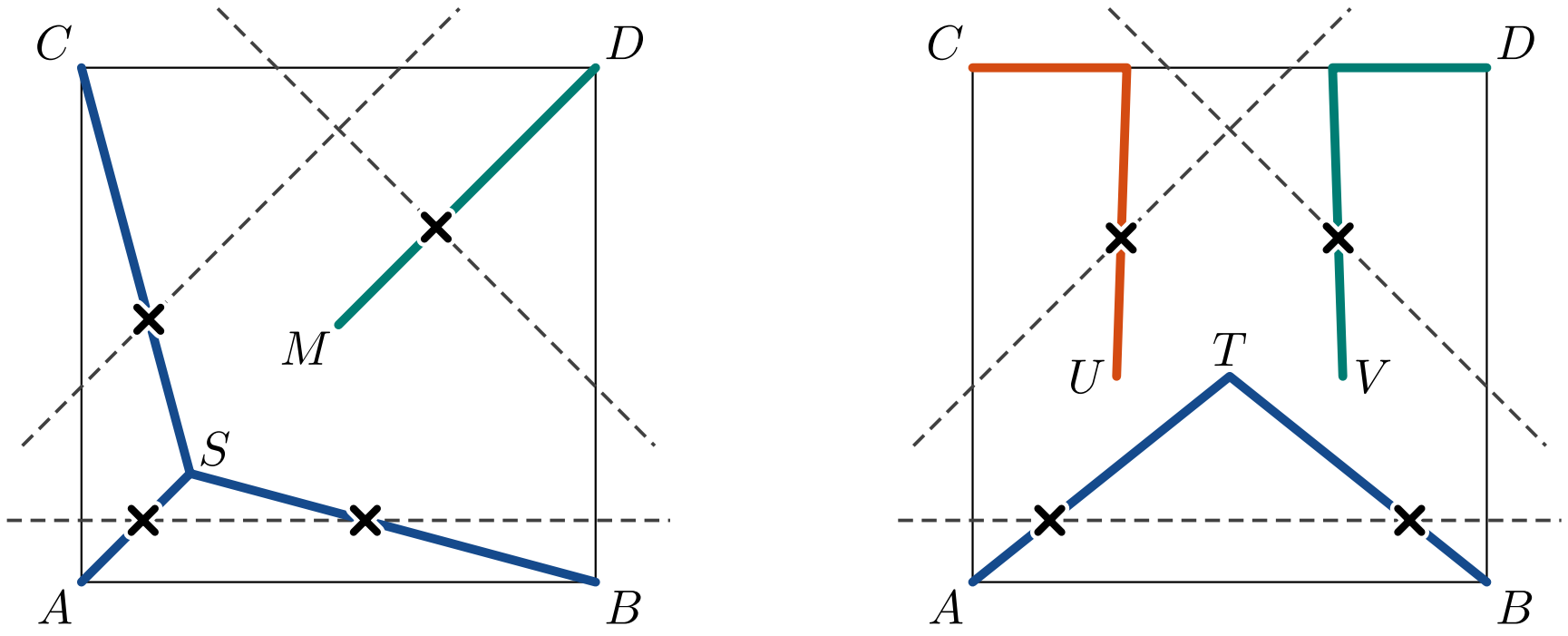

\setlength{\parindent}{0pt}
\setlength{\parskip}{.4\baselineskip plus .6pt minus .6pt}
\vspace{-.85\baselineskip}
\section{Introduction}\label{intro}
\setlength{\parskip}{.27\baselineskip plus .6pt minus .6pt}
Let $Q=[0,1]^2$ be the unit square. A set $E\subseteq Q$ is called an \emph{interior barrier} for $Q$ if every straight line that meets $Q$ also meets $E$. This includes lines that touch the square at a single corner. How short can such a barrier be?

A \emph{component} of $E$ is a maximal connected subset of $E$. Each component is therefore connected, whereas the union of any two distinct components is disconnected. An isolated point constitutes a component by itself.

Figure~\ref{example}(a) shows, up to symmetry, the classical two-component barrier recorded by Jones~\cite[Example~4.3, pp.~44--45]{JonesThesis}. It consists of the Steiner tree joining $A,B,C$ and the segment $DM$. A line meeting $Q$ but missing both components would have to separate $D$ from the tree. Since $M$ is the midpoint of $BC$, it lies on the same side as the tree, so the line would cross $DM$.

In Figure~\ref{example}(b), a line meeting $Q$ but missing all three polygonal arcs would separate one arc from the other two, and hence from every segment joining them. Yet each arc meets such a segment. The bend $T$ of the bottom arc is the midpoint of $UV$. In turn, $U$ lies between $A$ and the bend of the right arc, and $V$ between $B$ and the bend of the left arc.

The second barrier is longer. Can three components of positive length ever match or improve on the length of the first barrier?

Write $A=(0,0)$, $B=(1,0)$, $C=(0,1)$ and $D=(1,1)$. We measure length by one-dimensional Hausdorff outer measure $\Hone$. In Figure~\ref{example} this is just the sum of the segment lengths. The \emph{hull} of a component $F$ means its closed convex hull $\conv(\overline F)$.

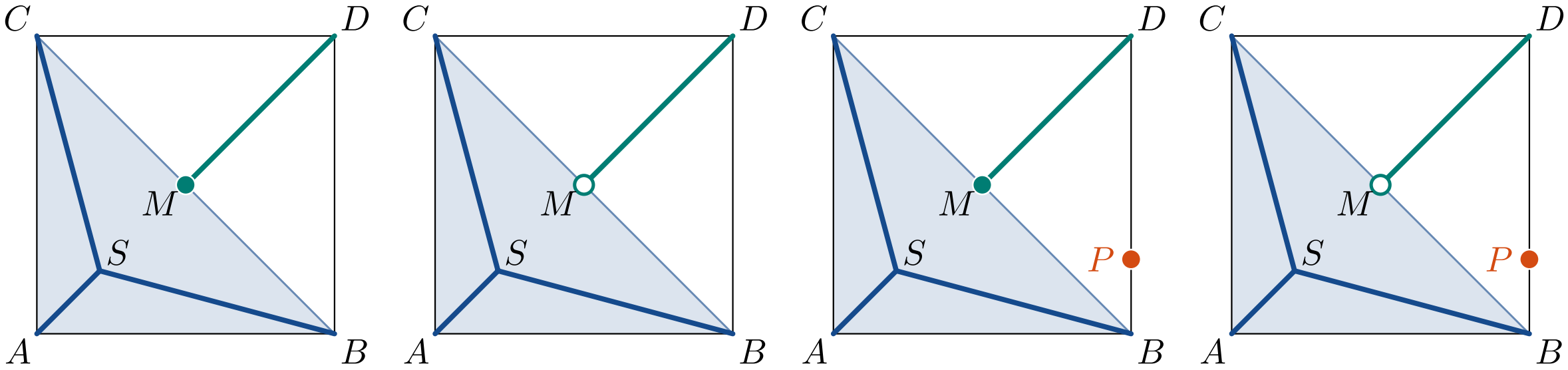
\begin{figure}[!ht]
\centering
\begin{tikzpicture}[x=2.96cm,y=2.96cm,font=\small,line join=round]
\pgfmathsetmacro{\s}{(3-sqrt(3))/6}
\foreach \i in {0,1,2,3}{
 \begin{scope}[xshift=\i*3.96cm]
  \coordinate (A) at (0,0); \coordinate (B) at (1,0);
  \coordinate (C) at (0,1); \coordinate (D) at (1,1);
  \coordinate (S) at (\s,\s); \coordinate (M) at (.5,.5);
  \fill[inkK!15] (A)--(B)--(C)--cycle;
  \draw[inkK!65,line width=.55pt] (B)--(C);
  \draw[frameQ] (A) rectangle (D);
  \draw[barrier,inkK] (A)--(S)--(B) (S)--(C);
  \draw[barrier,inkR] (M)--(D);
  \ifodd\i
   \filldraw[fill=white,draw=inkR,line width=.95pt] (M) circle (2.65pt);
  \else
   \filldraw[fill=inkR,draw=white,line width=.48pt] (M) circle (2.7pt);
  \fi
  \node[above right,inner sep=1.55pt] at (S) {$S$};
  \node[below left,inner sep=1.6pt] at (M) {$M$};
  \ifnum\i>1
   \coordinate (P) at (1,.25);
   \filldraw[fill=inkL,draw=white,line width=.48pt] (P) circle (2.75pt);
   \node[left,inkL,inner sep=4.5pt] at (P) {$P$};
  \fi
  \foreach \p/\pos in {A/below left,B/below right,C/above left,D/above right}
   \node[\pos,inner sep=1.4pt] at (\p) {$\p$};
  \node[anchor=base,inner sep=0pt] at ([yshift=-22pt].5,0)
   {\ifcase\i (a) $\mathcal B$\or
     (b) $\mathcal B\setminus\{M\}$\or
     (c) $\mathcal B\cup\{P\}$\or
     (d) $(\mathcal B\setminus\{M\})\cup\{P\}$\fi};
 \end{scope}
}
\end{tikzpicture}
\caption{The four equality cases in Theorem~\ref{main}, up to symmetry. All have length~$\Lambda$. The shaded triangle is the hull of the tree. An open circle marks the omitted centre $M$. In (c) and (d), the isolated point $P$ forms a third component and may lie anywhere in $Q\setminus\mathcal B$.}\label{fig:hulls}
\end{figure}

\setlength{\parskip}{.4\baselineskip plus .6pt minus .6pt}
\pagebreak[3]
Write $XY$ for the closed segment joining $X$ to $Y$. Let $s=(3-\sqrt3)/6$, $S=(s,s)$ and $M=(1/2,1/2)$. As shown in Figure~\ref{fig:hulls}(a), the classical barrier is
\[
 \mathcal B=AS\cup BS\cup CS\cup DM .
\]
The three arms at $S$ meet at angles of $120^\circ$. Their lengths sum to $\sqrt{2+\sqrt3}$, so
\[
 \Hone(\mathcal B)=\sqrt{2+\sqrt3}+\frac1{\sqrt2}
       =\frac{2+\sqrt3}{\sqrt2}=:\Lambda .
\]
Kawohl~\cite[\S I]{Kawohl} argued that $\Lambda$ is the minimum for at most two components. He conjectured that $\mathcal B$ remains minimizing for every fixed upper bound $k\ge2$ on the number of components~\cite[\S I, after (1.2)]{Kawohl}.

Removing $M$ from $\mathcal B$ leaves a two-component barrier of the same length (Figure~\ref{fig:hulls}(b)). The half-open segment $DM\setminus\{M\}$ remains connected. Every line through $M$ meets the path $BSC$, since it either contains $BC$ or separates $B$ from $C$. Shortening $DM$ at $M$ by any positive amount, however, lets a line parallel to $BC$ through the gap.

To either of these barriers we may add any point $P\in Q\setminus\mathcal B$. In each case $P$ forms a third component and adds no length, as shown in Figure~\ref{fig:hulls}(c) and~(d).

\begin{theorem}\label{main}
If an interior barrier $E$ for $Q$ has at most three components, then
\[
                  \Hone(E)\ge\Lambda=\frac{2+\sqrt3}{\sqrt2}.
\]
Up to a symmetry of $Q$, equality holds precisely for the sets
\[
   \mathcal B,\qquad \mathcal B\setminus\{M\},\qquad
   \mathcal B\cup\{P\},\qquad
   (\mathcal B\setminus\{M\})\cup\{P\},
\]
where $P$ is any point of $Q\setminus\mathcal B$. Panels~(a)--(d) of Figure~\ref{fig:hulls} show these cases in order.
\end{theorem}

\begin{corollary}\label{inf}
Every interior barrier with exactly three components, each of positive length, has length strictly greater than $\Lambda$. For any such barrier $E$, there exists another such barrier $F$ satisfying
\[
                   \Lambda<\Hone(F)<\Hone(E).
\]
Moreover, the infimum of the lengths of such barriers is $\Lambda$.
\end{corollary}
\begin{proof}
The strict lower bound follows from Theorem~\ref{main}. Consider the classical barrier $\mathcal B$ in Figure~\ref{fig:hulls}(a). Adjoining a sufficiently short vertical segment of length $\delta>0$ at the position of $P$ in Figure~\ref{fig:hulls}(c) gives a barrier $F$ with three components of positive length and total length $\Lambda+\delta$. Since $\delta$ can be chosen arbitrarily small, the assertions follow.
\end{proof}

\subsection{Previous work}
Dumitrescu and Jiang discuss the two-component case in~\cite[p.~2]{DJ} and, jointly with T\'oth, in~\cite[p.~129]{DJT}. For each fixed $k$, a theorem of Faber, Mycielski and Pedersen~\cite[Theorem~5]{FMP} guarantees the existence of a shortest compact interior barrier with at most $k$ components. The theorem leaves the value of the minimum to be determined.

If we allow any number of components but still require $E\subseteq Q$, the infimum of the lengths of interior barriers is unknown. Figure~\ref{example}(a) gives the upper bound $\Lambda$. For a lower bound, project $E$ and $Q$ orthogonally onto a line. The projection of $E$ must cover that of $Q$, since a perpendicular line through any missed point would meet $Q$ and miss $E$. For barriers consisting of finitely or countably many curves of finite total length, integrating over all directions gives Jones's lower bound of $2$, half the perimeter of the square~\cite{JonesThesis,Jones}.

When two segments overlap in projection, adding their projected lengths counts the overlap twice. By estimating how much overlap is unavoidable, Kawamura et~al.~\cite{KMOP} raised the lower bound for such barriers to $2.00002$. Kiderlen and Pausinger~\cite[Theorem~1.2]{KP} used constraints on the directions of segments in barriers of length close to $2$ to improve the bound to more than $2.000063$. For arbitrary interior barriers, Wang~\cite[Theorem~1]{Wang} studies pairs of intersections of the barrier with the same line and reports a computer-assisted lower bound greater than $2.3001$. These bounds leave open whether an interior barrier can be shorter than $\Lambda\approx2.639$.

How many components would a shorter barrier need? Each corner must belong to the barrier, since a line can meet $Q$ at that corner alone. A compact connected set and its convex hull meet exactly the same lines. Indeed, if a line misses a connected set, the entire set lies in one of the two open half-planes bounded by the line. Its convex hull therefore lies in the same half-plane. Provan et~al.~\cite[Lemma~2.10]{PBTW} used this observation to show that each component of a shortest polygonal barrier is a shortest tree joining the vertices of its hull.

By estimating component lengths and distances between hulls, \mbox{Mantis Discovery}~\cite[Theorem~1.2, Corollary~1.3 and \S8]{Mantis} showed that a closed interior barrier shorter than $\Lambda$ must have one of two arrangements of the corners. Either the four corners lie in four distinct components, or one component contains two adjacent corners and two others contain one corner each. In the latter case the three hulls are pairwise disjoint. This classification counts only the components containing corners. In either arrangement there may be other components that contain none.

By Theorem~\ref{main}, any interior barrier shorter than $\Lambda$ must have at least four components, whether or not it is closed. The three components containing the corners in the second arrangement cannot suffice on their own. This establishes the minimum length conjectured by Kawohl~\cite{Kawohl} for $k=3$. Theorem~\ref{main} also characterizes all minimizers with at most three components. In particular, a third component can occur at equality only as an isolated point. Every interior barrier with exactly three components, each of positive length, is therefore strictly longer than $\Lambda$, although the infimum remains $\Lambda$ (Corollary~\ref{inf}).

\subsection{The role of the third component}
The hulls of two components forming a barrier must meet, since a line strictly separating them would meet $Q$ and miss the barrier. With three components, two of the hulls may still meet, as they do at $M$ in Figure~\ref{fig:hulls}(c) and~(d). A common point $q$ gives a way to estimate both component lengths (Section~\ref{corners}). Each length is at least the distance from $q$ to any corner in the corresponding component. When the three hulls are pairwise disjoint, as in Figure~\ref{example}(b), we must find another geometric relation linking them.

Suppose the hulls $K,L,R$ are pairwise disjoint. Consider all segments joining a point of $L$ to a point of $R$. Since $L$ and $R$ are convex, these segments fill $\conv(L\cup R)$. If none met $K$, a line strictly separating $K$ from $\conv(L\cup R)$ would meet $Q$ and miss the entire barrier. Hence
\[
 K\cap\conv(L\cup R)\ne\varnothing.
\]

In Figure~\ref{example}(b), keep the upper arcs fixed and vary the height of $T=(0.5,h)$. The left arc runs from $C$ through $(0.3,1)$ to $U=(0.28,0.4)$. Its reflection in the vertical midline ends at $V=(0.72,0.4)$. The grey trapezoid below is $\conv(L\cup R)$.
\begin{center}
\begin{tikzpicture}[x=3.55cm,y=3.55cm,font=\small,line join=round]
\foreach \i/\heightT in {0/.5,1/.4,2/.3}{
 \begin{scope}[xshift=\i*5.35cm]
  \coordinate (A) at (0,0); \coordinate (B) at (1,0);
  \coordinate (C) at (0,1); \coordinate (D) at (1,1);
  \threeArcPoints{\heightT}
  \fill[inkK!14] (A)--(T)--(B)--cycle;
  \fill[black!9] (C)--(D)--(V)--(U)--cycle;
  \draw[black!65,thin] (C)--(U)--(V)--(D);
  \ifnum\i=0
   \begin{scope}
    \clip (.4,.4)--(T)--(.6,.4)--cycle;
    \foreach \x in {.30,.33,...,.60}
     \draw[black!85,line width=.46pt] (\x,.4)--++(.1,.1);
   \end{scope}
  \fi
  \draw[frameQ] (A) rectangle (D);
  \drawThreeArcs{barrier}
  \ifnum\i=2
   \draw[guide,black,line width=.8pt] (-.10,.35)--(1.10,.35);
   \node[below,inner sep=4pt] at (T) {$T$};
  \else
   \node[above,inner sep=3.4pt] at (T) {$T$};
  \fi
  \node[left,inner sep=2.5pt] at (U) {$U$};
  \node[right,inner sep=2.5pt] at (V) {$V$};
  \foreach \p in {U,V,T}\fill (\p) circle (1.35pt);
  \node at (.5,.11) {$K$};
  \node at (.193,.82) {$L$};
  \node at (.807,.82) {$R$};
  \foreach \p/\pos in {A/below left,B/below right,C/above left,D/above right}
   \node[\pos,inner sep=1.5pt] at (\p) {$\p$};
  \ifcase\i
   \node[below=9pt] at (.5,0) {(a) Overlap, $h=0.5$};
  \or
   \node[below=9pt] at (.5,0) {(b) Contact, $h=0.4$};
  \or
   \node[below=9pt] at (.5,0) {(c) Gap, $h=0.3$};
  \fi
 \end{scope}
}
\end{tikzpicture}
\end{center}
As $T$ descends, the hatched triangle $K\cap\conv(L\cup R)$ in (a) shrinks to the single point $T$ in (b). At $h=0.4$ we recover the barrier in Figure~\ref{example}(b). The horizontal line through $U$ and $V$ meets the three hulls only at $U,T,V$, in that order. Lowering $T$ any further opens a gap. In (c) the dashed line passes through this gap and misses all three arcs, so their union is no longer a barrier. Thus $h=0.4$ is the smallest height for which this construction remains a barrier.

Taking $K,L,R$ in turn as the middle hull gives three lines (Lemma~\ref{witness}). Each component closure meets the same lines as its hull. On the $i$-th line, choose a point $K_i$ in the closure of the component with hull $K$, and choose $L_i$ and $R_i$ similarly.

In the main case $A$ and $B$ are the only corners that share a component. This gives the lists
\[
 (A,B,K_1,K_2,K_3),\qquad (C,L_1,L_2,L_3),\qquad (D,R_1,R_2,R_3).
\]
Different labels may denote the same point. For instance, $K_2=A$ and $K_3=B$ in Figure~\ref{disj}. By Lemma~\ref{span}, each list can be spanned by a tree no longer than the corresponding component. It therefore suffices to bound the combined length of these trees from below.

Only the corners have prescribed positions. How can we bound the combined length of the three trees without knowing the positions of the remaining points? We use a force argument that underlies the generalized Maxwell formula of Ivanov and Tuzhilin~\cite{IT}. \mbox{Mantis Discovery}~\cite{Mantis} applied this argument to opaque sets. Consider an edge with endpoints $X$ and $Y$. For any vector $F$ with $|F|\leq 1$, the Cauchy--Schwarz inequality gives
\[
 |Y-X|\geq F\cdot(Y-X).
\]
The right-hand side depends linearly on the positions of the endpoints. By assigning suitable vectors, which we call \emph{forces}, to the leaves of a tree, we can eliminate the unknown junctions (Section~\ref{treeforces}). The resulting lower bound is the sum of the scalar products of the forces with the positions of their leaves. We call this sum the \emph{work} of the forces.

\begin{samepage}
The three collinearity relations allow us to eliminate the remaining unknown positions. On the first line, $K_1$ lies between $L_1$ and $R_1$, so $K_1=aL_1+(1-a)R_1$ for some $0<a<1$. Taking the scalar product with any vector $f$ gives
\[
 f\cdot K_1-af\cdot L_1-(1-a)f\cdot R_1=0.
\]
Although the forces $f,-af,-(1-a)f$ at $K_1,L_1,R_1$ do zero work in total, they affect the length estimates for all three trees. In particular, forces add along shared edges, as illustrated later in Section~\ref{edgechecks} for the trees in Figure~\ref{figtrees}. The difficulty is to choose the forces for all three triples simultaneously so that every edge carries a resultant force of norm at most one, while the corner forces yield a lower bound of at least $\Lambda$.
\par\end{samepage}

Sections~\ref{trees}--\ref{triples} reduce the problem to a length bound for these three trees (Proposition~\ref{finite}). The choice of forces in Sections~\ref{forces}--\ref{rotation} depends on which leaves share a junction. In Section~\ref{rotation}, a correction to one force sum can lower the work below $\Lambda$. A common rotation of the forces recovers the loss while preserving every edge constraint. Section~\ref{equality} completes the proof of Theorem~\ref{main} by showing that the four configurations illustrated in Figure~\ref{fig:hulls} exhaust the equality cases up to symmetry.

\section{Trees spanning prescribed points}\label{trees}
Our aim is to bound the length of a component from below using only the positions of finitely many prescribed points in its closure. For two points, their distance gives such a bound. For more than two points, we show that there exists a tree joining them whose length does not exceed that of the component. A lower bound valid for every such tree therefore applies to the component itself. The resulting trees need not form a barrier. We then use forces to obtain lower bounds without knowing the positions of the junctions.

Let $E$ be an interior barrier with at most three components and finite length. Write
\[
 K=\conv\overline{E_K},\qquad k=\Hone(E_K)
\]
for the hull and length of a component $E_K$, and similarly for $L,l$ and $R,r$.

We begin with a bound on the distance between two points of $K$. Let $\pi$ be orthogonal projection onto a line. Since $E_K$ is connected, $\pi(E_K)$ is an interval. By compactness, projecting $\overline{E_K}$ fills in any missing endpoints. Taking the convex hull leaves this closed interval unchanged, so
\[
 \pi(K)=\pi(\overline{E_K})=\overline{\pi(E_K)}.
\]
Projection cannot increase length, so the width of $K$ in any direction is at most $k$. Projecting onto the line through two distinct points $U,V\in K$ gives $|U-V|\le k$, even if the points lie outside $E_K$.

By Fremlin~\cite[Corollary~4I]{Fremlin}, each component is measurable and its closure adds a set of $\Hone$-measure zero. For example, taking the closure in Figure~\ref{fig:hulls}(b) restores $M$ without changing the length. In general, $\overline E$ is the union of the finitely many component closures. It has the same length as $E$ and at most as many components.

For the lower bound we need only the additivity of length over components, which follows directly. Number the components $E_i$. Each is relatively closed in $E$, so $E\cap\overline{E_i}=E_i$. The disjoint Borel sets
\[
 G_i=\overline{E_i}\setminus\bigcup_{j<i}\overline{E_j}
\]
satisfy $E\cap G_i=E_i$. Splitting along them gives $\Hone(E)=\sum_i\Hone(E_i)$.

\subsection{Spanning finitely many marks}
For more than two points we use a tree in place of a segment. We call the selected points of $\overline{E_K}$ \emph{marks}. We keep their positions fixed and vary the way they are joined.

A tree is a finite abstract tree drawn with straight edges. A vertex of degree one is a \emph{leaf}. A vertex of degree three is a \emph{trivalent junction}. The length $\len T$ is the sum of the edge lengths. Distinct edges that overlap are counted separately. An edge shared by several paths is counted only once. A crossing does not create a vertex.

\begin{samepage}
Consider the lower arc $ATB$ in Figure~\ref{example}(b). Join $A,B,T$ to a common junction $Z$. When $Z=T$ we recover the original arc. Moving $Z$ down by $0.1$ while keeping $T$ fixed gives a shorter tree. The two paths to $T$ now share the edge $ZT$, which we count only once.
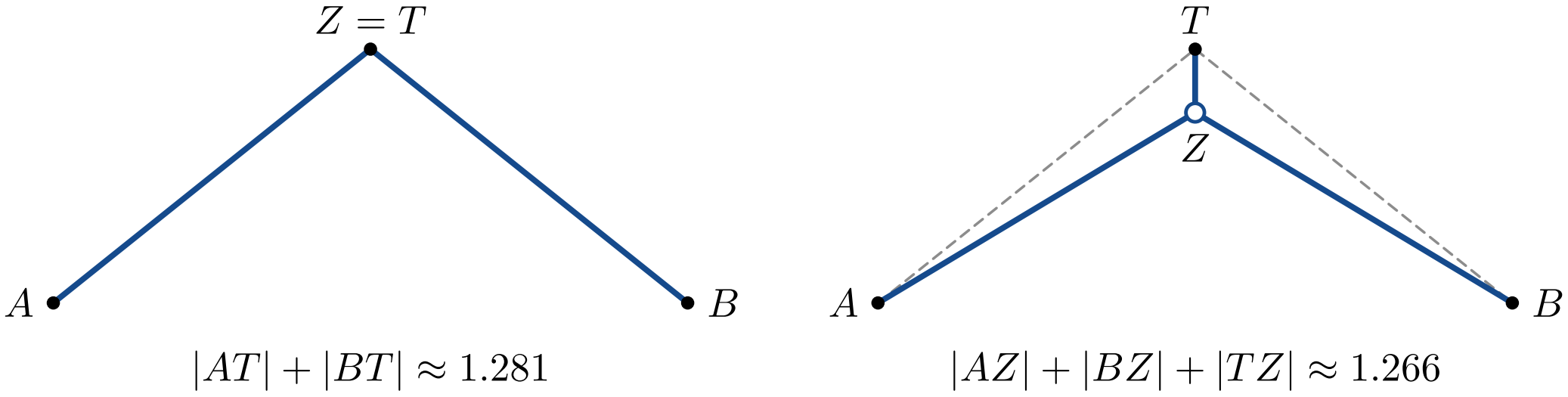
\begin{center}
\begin{tikzpicture}[x=5.55cm,y=5.55cm,font=\small,line join=round,line cap=round]
\foreach \shift in {0,1.30}{
 \begin{scope}[shift={(\shift,0)}]
  \coordinate (A) at (0,0);
  \coordinate (B) at (1,0);
  \coordinate (T) at (.5,.4);
  \ifdim\shift pt=0pt
   \draw[barrier,inkK] (A)--(T)--(B);
   \node[above] at (T) {$Z=T$};
   \node[below=8pt] at (.5,0) {$|AT|+|BT|\approx 1.281$};
  \else
   \coordinate (Z) at (.5,.3);
   \draw[guide,black!45] (A)--(T)--(B);
   \draw[barrier,inkK] (A)--(Z)--(B) (Z)--(T);
   \fill[white] (Z) circle (2.3pt);
   \draw[inkK,line width=.9pt] (Z) circle (2.3pt);
   \node[below=1.5pt] at (Z) {$Z$};
   \node[above] at (T) {$T$};
   \node[below=8pt] at (.5,0) {$|AZ|+|BZ|+|TZ|\approx 1.266$};
  \fi
  \foreach \p in {A,B,T}{\fill[black] (\p) circle (1.65pt);}
  \node[left=1pt] at (A) {$A$};
  \node[right=1pt] at (B) {$B$};
 \end{scope}
}
\end{tikzpicture}
\end{center}
\end{samepage}
Although the tree is strictly shorter in this example, the following lemma guarantees only that its length does not exceed that of the component.

The next lemma follows from Swanepoel~\cite[Theorem~1 and Corollary~4]{Swanepoel}. We include the covering argument~\cite[pp.~15--16 of the arXiv version]{Swanepoel} to allow coincident labels and trivalent junctions. See also Wang~\cite[Lemma~2]{Wang} for an approximation in projection.

We cover $E_K$ by small open sets whose diameters sum to nearly $k$. Since $E_K$ is connected, chains of overlapping sets link points near the marks. We join points in successive overlaps by straight segments and use the diameters to bound the length of the resulting tree.

\begin{lemma}\label{span}
Given $p\ge2$ labelled points of $\overline{E_K}$, there is a tree of length at most $k$ whose leaves are the given points and whose internal vertices have degree three. The tree can be drawn in the convex hull of the points. Distinct labels may occupy the same point, and edges of length zero are allowed.
\end{lemma}
\begin{proof}
Fix $\epsilon,\delta>0$. Approximate the marks by points of $E_K$ with total displacement below $\epsilon$. By the definition of $\Hone$, cover $E_K$ by countably many sets of diameter at most $\delta/2$ with sum of diameters below $k+\epsilon$. Enlarge them to open sets of diameter at most $\delta$, keeping the sum below $k+\epsilon$.

Discard sets missing $E_K$. Form a graph on the remaining sets, joining two if they meet in $E_K$. The graph is connected, since otherwise the sets in one graph component and those in the others would separate $E_K$. Choose a covering set for each approximating point. Join the chosen vertices by finitely many paths, take a spanning tree of their union, attach one leaf per label and prune unlabelled leaves.

We next replace the covering sets by straight segments. For each edge between sets choose a point of $E_K$ in their intersection. At a covering vertex $v$ of degree $d_v$ this gives one point per edge, counting the approximating points on leaf edges. Join one point to the others by $d_v-1$ segments. Connect the two copies of each intersection point by an edge of length zero and each approximating point to its mark.

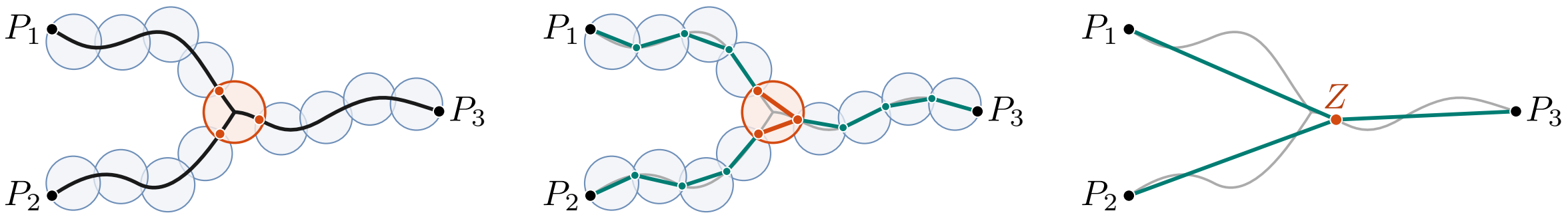
\begin{minipage}{\linewidth}
\begin{center}
\begin{tikzpicture}[x=.202pt,y=-.202pt,font=\small,line join=round,line cap=round,
  coverdot/.style={draw=white,line width=.38pt},
  coverpath/.style={line width=1.08pt},
  contact/.style={draw=inkK!62,line width=.40pt,fill=inkK!7,fill opacity=.72}]
\foreach \panel in {0,1,2}{
 \begin{scope}[xshift=\panel*152pt]
  \coordinate (Z) at (358.65,168.58);
  \ifnum\panel<2
   \draw[contact] (283.56,98.81) circle (7.780pt);
   \draw[contact] (235.00,49.39) circle (7.780pt);
   \draw[contact] (167.54,60.41) circle (7.780pt);
   \draw[contact] (99.46,59.53) circle (7.780pt);
   \draw[contact] (283.12,216.00) circle (7.621pt);
   \draw[contact] (230.76,259.74) circle (7.621pt);
   \draw[contact] (165.27,248.29) circle (7.621pt);
   \draw[contact] (98.62,257.46) circle (7.621pt);
   \draw[contact] (389.28,181.25) circle (7.352pt);
   \draw[contact] (452.06,165.51) circle (7.352pt);
   \draw[contact] (513.03,139.73) circle (7.352pt);
   \draw[contact] (578.35,146.85) circle (7.352pt);
   \draw[draw=inkL,line width=.68pt,fill=inkL!12,fill opacity=.8] (324,158) circle (8.686pt);
  \fi
  \ifnum\panel=0
   \tikzset{oldcurve/.style={black!90,line width=1.04pt}}
  \else
   \tikzset{oldcurve/.style={black!33,line width=.70pt}}
  \fi
  \draw[oldcurve] (324,158) .. controls (276.00,98.00) and (257.00,24.00) .. (189.00,52.00) .. controls (134.00,75.00) and (119.00,74.00) .. (69.00,42.00);
  \draw[oldcurve] (324,158) .. controls (284.00,221.00) and (237.00,283.00) .. (189.00,258.00) .. controls (153.00,239.00) and (122.00,239.00) .. (69.00,275.00);
  \draw[oldcurve] (324,158) .. controls (365.00,159.00) and (384.00,205.00) .. (446.00,169.00) .. controls (523.00,124.00) and (541.00,135.00) .. (610.00,157.00);
  \ifnum\panel=1
   \draw[coverpath,inkR] (302.69,128.32)--(262.71,70.51)--(200.47,48.11)--(133.31,67.82)--(69.00,42.00);
   \draw[coverpath,inkR] (303.82,188.47)--(259.48,241.02)--(197.07,261.40)--(131.14,246.46)--(69.00,275.00);
   \draw[coverpath,inkR] (358.65,168.58)--(422.10,179.71)--(481.59,150.28)--(546.10,138.96)--(610.00,157.00);
   \draw[coverpath,inkL,line width=1.24pt] (302.69,128.32)--(Z)--(303.82,188.47);
   \foreach \pt in {(262.71,70.51),(200.47,48.11),(133.31,67.82),(259.48,241.02),(197.07,261.40),(131.14,246.46),(422.10,179.71),(481.59,150.28),(546.10,138.96)} \draw[coverdot,fill=inkR] \pt circle (1.20pt);
  \fi
  \ifnum\panel<2
   \foreach \pt in {(302.69,128.32),(303.82,188.47),(358.65,168.58)} \draw[coverdot,fill=inkL] \pt circle (1.42pt);
  \else
   \draw[coverpath,inkR] (69,42)--(Z)--(69,275) (Z)--(610,157);
   \draw[coverdot,fill=inkL] (Z) circle (1.68pt);
  \fi
  \ifnum\panel=2
   \node[above=2.0pt,inner sep=1pt,text=inkL!86!black] at (Z) {$Z$};
  \fi
  \foreach \at/\num/\pos in {(69,42)/1/left,(69,275)/2/left,(610,157)/3/right}{
   \draw[coverdot,fill=black] \at circle (1.65pt);
   \node[\pos=2.1pt,inner sep=0.4pt,text=black] at \at {$P_{\num}$};
  }
  \node[below,inner sep=0pt] at (339,341)
   {\ifcase\panel (a) Cover the component\or (b) Join the points\or (c) Straighten the paths\fi};
 \end{scope}
}
\end{tikzpicture}
\end{center}
Here $p=3$. In (b) we draw one segment in each blue disc. The central disc has three points to join, so we draw two segments there. The extra segment has length at most $\delta$. Straightening the three paths to their common junction $Z$ gives (c).
\end{minipage}

Each covering vertex $v$ has degree $d_v\ge2$ after pruning. With $p$ leaves, the degree sum formula gives $\sum_v(d_v-2)=p-2$ over the covering vertices. For each set $U_v$ allow its diameter for the first segment and $\delta$ for each of the $d_v-2$ others. This bounds the length by
\[
 \epsilon+\sum_v(d_v-1)\operatorname{diam} U_v
 \le k+2\epsilon+(p-2)\delta .
\]
Project the vertices onto the convex hull of the marks and rejoin adjacent vertices by straight segments. Replace the two edges at each unlabelled vertex of degree two by one segment. Neither operation increases length. Split higher degrees into trivalent junctions using zero-length edges.

Trivalence fixes the number of junctions at $p-2$, so only finitely many labelled tree types are possible for fixed $p$. We count these types for four and five leaves in Section~\ref{edgechecks}. As $\epsilon,\delta\to0$, compactness of the hull gives a subsequence of fixed type along which all junctions converge. By continuity, the limiting tree has length at most $k$.
\end{proof}

\begingroup\linespread{.96}\selectfont\setlength{\parskip}{.21\baselineskip plus .6pt minus 1.2pt}
\enlargethispage{1.25\baselineskip}
\subsection{Forces on a tree}\label{treeforces}
How can we bound the length of a tree without locating its junctions? Consider a \emph{tripod} with leaves $P_1,P_2,P_3$ and junction $Z$, as in the example above. We say that the forces $F_i$ are \emph{balanced} if $\sum_i F_i=0$. Choose balanced forces with $|F_i|\le1$. By Cauchy--Schwarz,
\[
       \sum_{i=1}^3 |P_i-Z|
     \ge \sum_{i=1}^3 F_i\cdot(P_i-Z)
      = \sum_{i=1}^3 F_i\cdot P_i .
\]
The term involving $Z$ vanishes because the forces sum to zero. We call the last sum the \emph{work} of the forces.

In a larger tree, follow the paths from a common root to the leaves. Suppose only the paths to $P_1$ and $P_2$ use an edge of displacement $d$. Its contribution to the work is $(F_1+F_2)\cdot d$, but its length $|d|$ is counted only once. We therefore impose $|F_1+F_2|\le1$. This does not follow from the two individual force bounds.

Deleting an edge partitions the leaves. The force sums on the two sides, called \emph{cut sums}, differ only by sign under balance. A trivalent tree with four leaves has one internal edge. In the example below it separates $A,P$ from $D,N$, a split we denote by $AP\mid DN$.
\par\nobreak
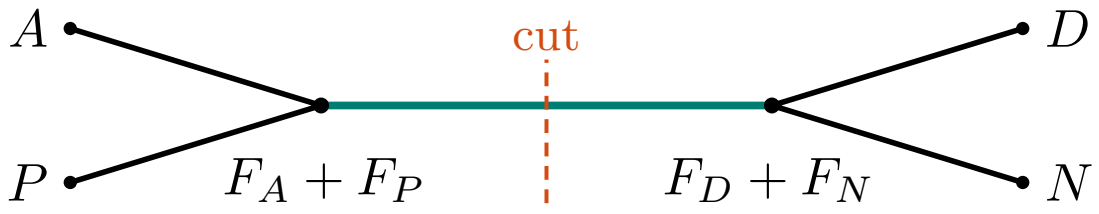
{\centering
\begin{tikzpicture}[x=1.05cm,y=.76cm,font=\small]
  \coordinate (U) at (-1.42,0);
  \coordinate (V) at (1.42,0);
  \draw[barrier,inkR] (U)--(V);
  \foreach \j/\s/\topname/\botname/\side in {U/-1/A/P/left,V/1/D/N/right}{
    \draw[branch] (3.0*\s,0.67) node[\side] {$\topname$} -- (\j)
                  -- (3.0*\s,-0.67) node[\side] {$\botname$};
    \fill (\j) circle (1.5pt) (3.0*\s,0.67) circle (1.25pt) (3.0*\s,-0.67) circle (1.25pt);
  }
  \draw[inkL,dash pattern=on 2.6pt off 1.8pt,line width=.75pt]
       (0,-.85)--(0,.40) node[above,inner sep=1.5pt] {\footnotesize cut};
  \node at (-1.4,-.65) {$F_A+F_P$};
  \node at ( 1.4,-.65) {$F_D+F_N$};
\end{tikzpicture}\par}
\nobreak
Each outer edge isolates one leaf, so the four outer edges give the individual bounds $|F_i|\le 1$. Since $F_A+F_P=-(F_D+F_N)$, the internal edge requires just one further check, $|F_A+F_P|\le 1$.

\par\endgroup
The following inequality underlies the generalized Maxwell formula of Ivanov and Tuzhilin~\cite[Theorem~1]{IT}. Mantis Discovery~\cite[Lemma~2.4]{Mantis} states it for cut sums of norm at most one. We allow an arbitrary common bound $m_0\geq 0$.

\begin{lemma}\label{work}
Let $P_i$ be the leaves of a tree $T$, with vectors $F_i$ satisfying $\sum_i F_i=0$. If each cut sum has norm at most $m_0$, then
\[
                  \sum_i F_i\cdot P_i\le m_0\len T .
\]
\end{lemma}
\begin{proof}
Orient edges away from a root $Z$. Let $d_j$ be the displacement of edge $j$ and $S_j$ the sum of the forces at the leaves whose paths from $Z$ use that edge. By balance, subtracting $Z$ from every leaf position leaves the work unchanged. Expanding each displacement along its path from $Z$ and collecting terms by edge gives
\[
 \sum_i F_i\cdot P_i=\sum_i F_i\cdot(P_i-Z)
   =\sum_j S_j\cdot d_j
   \le \sum_j |S_j|\,|d_j|\le m_0\len T .\qedhere
\]
\end{proof}

\enlargethispage{.95\baselineskip}
For $m_0=1$, each difference $|d_j|-S_j\cdot d_j$ is nonnegative. Hence equality holds precisely when $S_j=d_j/|d_j|$ on every edge of positive length.

Let $T_K$ be a tree supplied by Lemma~\ref{span}. If the forces balance and every cut sum has norm at most one, the two lemmas give
\[
           \sum_i F_i\cdot P_i\ \le\ \len T_K\ \le\ k.
\]
The work at the marks thus gives a lower bound for the length of the original component. Lemma~\ref{span} does not specify which tree type occurs. We must therefore establish the desired lower bound for every possible tree type, although the forces may be chosen separately for each.

When two hulls meet, a point in their intersection need not belong to either component closure. To use such a point in Section~\ref{adjacentpair}, we extend the tripod estimate to arbitrary points of the hull. Write the minimum tripod length as
\[
 \sigma(U,V,W)=\min_Z\bigl(|Z-U|+|Z-V|+|Z-W|\bigr).
\]
The minimum exists since the sum is continuous and tends to infinity with $|Z|$. By Lemma~\ref{span}, $\sigma(U,V,W)\le k$ whenever $U,V,W\in\overline{E_K}$. Interpolating two minimizing junctions and applying the triangle inequality to each arm shows that $\sigma$ is jointly convex. We can therefore replace $U$ by a convex combination of points of $\overline{E_K}$ without losing the bound. Repeating this for $V$ and $W$ yields $\sigma(U,V,W)\le k$ for all $U,V,W\in K$.

\section{Corner configurations and intersecting hulls}\label{corners}
With at most three components, two of the four corners must lie in the same component. Case~(a) applies if any component contains opposite corners. Otherwise, either two components each contain an adjacent pair, as in~(b), or just one pair shares a component. In the latter case let $K$ be the hull of the component containing the pair and $L,R$ the other two hulls. If any two hulls meet, then $L$ meets $R$ as in~(c), or $K$ meets one of them as in~(d).

For completeness we give the arguments for these four cases, following Mantis Discovery~\cite{Mantis}. Section~\ref{equality} uses the same estimates to analyze equality. In the examples below, thick lines show the components, shading shows their hulls, and dots mark contacts between hulls.
\par\smallskip
{\centering
\begin{tikzpicture}[x=79pt,y=79pt,font=\small,line join=round,line cap=round,
 hullK/.style={fill=inkK!13,draw=inkK!70,line width=.45pt},
 hullL/.style={fill=inkL!14,draw=inkL!75!black,line width=.45pt},
 hullR/.style={fill=inkR!14,draw=inkR!75!black,line width=.45pt},
 dot/.style={draw=white,fill=black,line width=.45pt},
 every node/.style={inner sep=1.1pt}]
\foreach \i in {0,1,2,3}{
 \begin{scope}[xshift=\i*114pt]
 \coordinate (A) at (0,0); \coordinate (B) at (1,0);
 \coordinate (C) at (0,1); \coordinate (D) at (1,1);
 \draw[frameQ] (A) rectangle (D);
 \ifcase\i
   \path[hullK] (A)--(.16,.72)--(D)--(.84,.28)--cycle;
   \draw[inkK,barrier] (A)--(D) (.16,.72)--(.84,.28);
   \draw[inkL,barrier] (C)--(.58,.86);
   \draw[inkR,barrier] (B)--(.42,.14);
   \path[dot] (.58,.86) circle (1.78pt) (.42,.14) circle (1.78pt);
   \node at (.34,.49) {$K$}; \node at (.09,.83) {$L$}; \node at (.91,.17) {$R$};
 \or
   \path[hullK] (A)--(.21,.50)--(.79,.50)--(B)--cycle;
   \path[hullL] (C)--(.5,.5)--(D)--cycle;
   \coordinate (J) at (.50,.23);
   \draw[inkK,barrier] (A)--(J)--(B) (.21,.50)--(J)--(.79,.50);
   \draw[inkL,barrier] (C)--(.50,.50)--(D);
   \path[dot] (.50,.50) circle (1.78pt);
   \node at (.5,.09) {$K$}; \node at (.5,.82) {$L$};
 \or
   \path[hullK] (A)--(.5,.4)--(B)--cycle;
   \path[hullL] (C)--(.50,.91)--(.50,.59)--(.23,.4)--cycle;
   \path[hullR] (D)--(.50,.75)--(.77,.4)--cycle;
   \draw[inkK,barrier] (A)--(.5,.4)--(B);
   \draw[inkL,barrier] (.5,.91)--(C)--(.23,.4)--(.5,.59);
   \draw[inkR,barrier] (D)--(.5,.75)--(.77,.4);
   \path[dot] (.5,.75) circle (1.78pt);
   \node at (.5,.13) {$K$}; \node at (.31,.72) {$L$}; \node at (.79,.73) {$R$};
 \or
   \path[hullK] (A)--(.40,.58)--(B)--cycle;
   \path[hullL] (C)--(.50,.90)--(.20,.29)--cycle;
   \draw[inkK,barrier] (A)--(.43,.19)--(B) (.43,.19)--(.40,.58);
   \draw[inkL,barrier] (.50,.90)--(C)--(.20,.29);
   \draw[inkR,barrier] (D)--(.75,.45);
   \path[dot] (.20,.29) circle (1.78pt);
   \node at (.55,.30) {$K$}; \node at (.235,.70) {$L$}; \node at (.91,.56) {$R$};
 \fi
 \foreach \p/\pos in {A/below left,B/below right,C/above left,D/above right}
   \node[\pos] at (\p) {$\p$};
 \node at (.5,-.26) {\ifcase\i (a) Opposite pair\or (b) Two adjacent pairs\or
    (c) $L$ meets $R$\or (d) $K$ meets $L$\fi};
 \node at (.5,-.455) {\ifcase\i $\Hone(E)\ge\Lambda$\or $\Hone(E)\ge1+\sqrt3$\or
    $\Hone(E)\ge1+\sqrt3$\or $\Hone(E)\ge\Lambda$\fi};
 \end{scope}
}
\end{tikzpicture}\par}
\smallskip

In the remaining case, only one adjacent pair shares a component and the three hulls are pairwise disjoint, as in Figure~\ref{example}(b). We establish the lower bound for this case in Sections~\ref{triples}--\ref{rotation}.

\subsection{Opposite corners and two adjacent pairs}\label{simple}
\begingroup
\setlength{\abovedisplayskip}{3.5pt plus 1pt minus 1pt}
\setlength{\belowdisplayskip}{3.5pt plus 1pt minus 1pt}
\setlength{\abovedisplayshortskip}{0pt plus 1pt}
\setlength{\belowdisplayshortskip}{3pt plus 1pt minus 1pt}
\setlength{\parskip}{3pt plus 1pt minus 1pt}
Project perpendicular to the line through the chosen pair. The component widths sum to at least the width of $Q$ in this direction. We bound the excess of length over width for the component containing the pair. Put
\[
 e=(1,1)/\sqrt2,\quad m=(1,-1)/\sqrt2,\quad
 t=\sqrt3/2,\quad \kappa=\sqrt2\,t .
\]
Then $\Lambda=\sqrt2+\kappa$. The two estimates below and the forces used to prove them appear in Mantis Discovery~\cite[Lemma~3.1(2)--(3)]{Mantis}.

\emph{(a) Opposite corners.} By symmetry take $A,D\in E_K$. Choose $P,N\in\overline{E_K}$ maximizing and minimizing $m\cdot X$, respectively. The square has width $\sqrt2$ in direction $m$, while $K$ has width $m\cdot(P-N)$. Thus the remaining components must cover at least $\sqrt2-m\cdot(P-N)$ in projection. To reach $\Lambda$ it suffices to prove
\begin{equation}\label{diagwidth}
             k\ge\kappa+m\cdot(P-N).
\end{equation}
On the tree for $A,D,P,N$ from Lemma~\ref{span}, use $m,-m$ at $P,N$ and $F_D=-F_A$ with
\[
 F_A=
 \begin{cases}
 -te-m/2 &\text{for the split }AP\mid DN,\\
 -te+m/2 &\text{for the split }AN\mid DP,\\
 -e &\text{for the split }AD\mid PN.
 \end{cases}
\]
The internal cut sum is $-te\pm m/2$ or zero, up to sign, so all bounds hold by $t^2+1/4=1$. The forces at $P,N$ contribute exactly the projected width, and those at $A,D$ contribute $\kappa$ or $\sqrt2$. Lemma~\ref{work} gives~\eqref{diagwidth}, hence $\Hone(E)\ge\Lambda$. This includes components with three or four corners.

\emph{(b) Two adjacent pairs.} Now suppose $A,B\in E_K$ and put $H=\max_{(x,y)\in K}y$. The forces $(-t,-1/2)$, $(t,-1/2)$ and $(0,1)$ at $A,B$ and a highest point give $k\ge t+H$ by the tripod bound. If $C,D\in E_L$, reflection gives $l\ge t+G$ for $G=1-\min_{(x,y)\in L}y$. Thus each of these two components contributes at least $t$ beyond its vertical width. The widths of all components sum to at least one, so
\[
              \Hone(E)\ge 1+2t=1+\sqrt3>\Lambda .
\]

\vspace{-.65\baselineskip}
\subsection{One adjacent pair}\label{adjacentpair}
\setlength{\abovedisplayskip}{3.5pt plus 1pt minus 1pt}
\setlength{\belowdisplayskip}{3.5pt plus 1pt minus 1pt}
\setlength{\abovedisplayshortskip}{0pt plus 1pt}
\setlength{\belowdisplayshortskip}{3pt plus 1pt minus 1pt}
\setlength{\parskip}{3pt plus 1pt minus 1pt}
It remains to treat $A,B\in E_K$, $C\in E_L$ and $D\in E_R$. With one adjacent pair, vertical projection as in~(b) gives only $1+t<\Lambda$. A point common to two hulls lets us estimate both component lengths together, as in Mantis Discovery~\cite[Propositions~4.1--4.2]{Mantis}.

\emph{(c) The hulls $L$ and $R$ meet.} Take $q\in L\cap R$ and let $Z$ be a lowest point of $L\cup R$, say in $L$ by reflection. Then $H\ge Z_y$, since otherwise a horizontal line between these heights would miss the barrier. Since $q$ belongs to both hulls, $l\ge\sigma(C,Z,q)$ and $r\ge |D-q|$. Extending the arm at $q$ to $D$ and applying the reflected tripod bound gives
\[
 l+r\ge \sigma(C,Z,q)+|D-q|\ge \sigma(C,Z,D)\ge t+1-Z_y .
\]
Adding $k\ge t+H$ gives $\Hone(E)\ge 1+\sqrt3>\Lambda$.

\emph{(d) The hull $K$ meets $L$ or $R$.} By reflection we may take $q_1\in K\cap L$. As in~(a), we project perpendicular to the line joining two opposite corners. Here $B$ and $C$ belong to different components, so we seek an estimate for their combined length. Choose $P\in\overline{E_K}\cup\overline{E_L}$ maximizing $e\cdot X$. The projection of $K\cup L$ onto the diagonal $AD$ ends at level $e\cdot P$. Only $E_R$ can cover the remaining interval $(e\cdot P,\sqrt2]$, so $r\ge\sqrt2-e\cdot P$. It suffices to prove
\begin{equation}\label{reach}
                     k+l\ge \kappa+e\cdot P .
\end{equation}

Use forces $-e,e$ at $A,P$ for the term $e\cdot P$. To supply $\kappa$ at $B,C$ we need $-w,w$ with $w\cdot(C-B)=\kappa$, or $w\cdot m=-t$. The unit choices are
\[
 f=e/2-tm,\qquad g=-e/2-tm,\qquad w\in\{f,g\}.
\]
\par\endgroup
If $P\in\overline{E_L}$, the contact point $q_1$ joins two minimizing tripods, one for $A,B,q_1$ and the other for $C,P,q_1$. Their total length is at most $k+l$ by Section~\ref{trees}. Both edges incident with $q_1$ give the split $AB\mid PC$. Taking $w=g$ gives $|e+g|=1$, so Lemma~\ref{work} yields~\eqref{reach}.

If $P\in\overline{E_K}$, the marks $A,B,P$ all lie in $\overline{E_K}$, but the contact point $q_1$ need not. A tree spanning the three marks may therefore miss $q_1$.
To prove~\eqref{reach}, we seek a tree $T$ joining $A,B,P$ and a point $q$ on a chord of $T$ such that $\len T+|C-q|\le k+l$. The next lemma bounds this sum below by $e\cdot P+\kappa$. Section~\ref{eqadj} will use the strict inequality.

Recall that $e$ and $m$ are unit vectors along $\overrightarrow{AD}$ and $\overrightarrow{CB}$, respectively, and $\kappa=\Lambda-\sqrt2$.

\begin{lemma}\label{chord}
Let $T$ be a tree in $Q$ consisting of three polygonal arms from a common junction to $A,B,P$. If $q$ lies on a segment joining any two points of $T$, then
\[
                  \len T+|C-q|\ge e\cdot P+\kappa .
\]
The inequality is strict if $T$ contains no pair of opposite corners and $C-q$ is a nonzero vector parallel to $m$.
\end{lemma}
\begin{proof}
Let $X$ be either endpoint of the chord through $q$. To apply Lemma~\ref{work} to $T$, transfer the force $w$ from $C$ to $X$. This changes the work by $w\cdot(X-C)$. Attach a leaf by a zero-length edge at $X$, choosing a preimage at crossings and retaining any existing label on a separate leaf. On the $A$ arm the split is $AX\mid BP$, so $w=f$ works since $|f-e|=1$. On the $P$ arm the split is $PX\mid AB$, so $w=g$ works since $|g+e|=1$. On the $B$ arm the internal cut sum is zero, and at the junction either choice works. Lemma~\ref{work} and $|C-q|\ge w\cdot(C-q)$ give
\begin{equation}\label{att}
        \len T+|C-q|\ge e\cdot P+\kappa+w\cdot(X-q).
\end{equation}
This suffices if $w\cdot(X-q)\ge0$. Under the additional hypotheses the estimate is strict since neither $f$ nor $g$ is parallel to $m$.

If both endpoints permit the same $w$, at least one satisfies $w\cdot(X-q)\ge0$ since $q$ lies between them. The only remaining case has $U$ on the $A$ arm and $V$ on the $P$ arm, with
\[
                f\cdot(U-q)<0,\qquad g\cdot(V-q)<0 .
\]
In particular $q$ lies strictly between $U$ and $V$. Write $v=V-U=(x,y)$, $\lambda=|v|$ and $n=(-y,x)$. We have $f\cdot v>0$ and $g\cdot v<0$. Consequently both numbers
\[
                   (x+y)/2\ \pm\ t(x-y)
\]
are positive. Their product is $(x+y)^2-3\lambda^2/2$, whence $x+y>\kappa\lambda$.

The normal $n$ eliminates the position of $q$ along the chord. Cutting at $U,V$ gives
\[
          \len T\ge |U-A|+\sigma(U,B,V)+|P-V| .
\]
At $U,B,V$ use $n/2-tv,-n,n/2+tv$, balanced forces of norm $\lambda$ with work $n\cdot(U-B)+t\lambda^2$. Add $\lambda|C-q|\ge n\cdot(C-q)$ and project the outer displacements onto $\lambda e$. Since $n\cdot(q-U)=0$, this gives
\begin{align*}
 \lambda\bigl(\len T+|C-q|-e\cdot P\bigr)
  &\ge n\cdot(C-B)+t\lambda^2-\lambda e\cdot v\\
  &= x+y+t\lambda^2-\lambda(x+y)/\sqrt2 .
\end{align*}
Subtracting $\lambda\kappa$ leaves $(x+y-\kappa\lambda)(1-\lambda/\sqrt2)\ge0$. The first factor is positive. The second is nonnegative since $U,V\in Q$, and vanishes only at opposite corners.
\end{proof}

To finish~\eqref{reach} for $P\in\overline{E_K}$, replace $q_1$ by the nearest point $q_0$ of $K$ to $C$, as in~(i). Then $l\ge |C-q_1|\ge |C-q_0|$. Since $q_0$ lies on a supporting line of $K$, we can express it as a convex combination of at most two points of $\overline{E_K}$ and include them in the tree.

Indeed, $C\notin\overline{E_K}$ by relative closedness, so $C\notin K$ by extremality. The supporting line through $q_0$ perpendicular to $C-q_0$ cuts out a segment $XY$, possibly a single point. Its endpoints belong to $\overline{E_K}$ since only points on the line can contribute to a convex combination there. Write $q_0=(1-z)X+zY$ with $0\le z\le1$.
\par\smallskip
{\centering
\begin{tikzpicture}[x=96pt,y=96pt,font=\small,line join=round,line cap=round,
 point/.style={fill=inkK,draw=white,line width=.35pt},
 focus/.style={fill=black,draw=white,line width=.45pt},
 every node/.style={inner sep=2.6pt}]
\foreach \i in {0,1,2}{
 \begin{scope}[xshift=\i*155pt]
  \coordinate (A) at (0,0); \coordinate (B) at (1,0);
  \coordinate (C) at (0,1); \coordinate (P) at (.92,.78);
  \coordinate (X) at (.08,.42); \coordinate (Y) at (.58,.92);
  \coordinate (U) at (.22,.23); \coordinate (V) at (.74,.57);
  \coordinate (J) at (.58,.19); \coordinate (Q) at (.48,.40);
  \coordinate (N) at (.33,.67); \coordinate (H) at (.475,.815);

  \ifnum\i=0
    \filldraw[fill=inkK!10,draw=inkK!65,line width=.58pt] (A)--(X)--(Y)--(P)--(B)--cycle;
    \draw[inkK,line width=1.15pt] (X)--(Y);
    \draw[inkL,line width=1.35pt] (C)--(H);
    \draw[black,guide] (C)--(N);
    \draw[black,line width=.5pt] (.292,.632)--(.254,.67)--(.292,.708);
    \node at (.51,.29) {$K$};
    \node[above] at (.275,.927) {$L$};
    \path[focus] (H) circle (1.9pt);
    \node[below right,inner sep=2pt] at (H) {$q_1$};
    \node[below right,inner sep=2pt] at (N) {$q_0$};
  \else
    \draw[inkK,barrier] (A)--(U)--(J)--(V)--(P) (B)--(J);
    \ifnum\i=1
      \draw[inkL,line width=1.35pt] (X)--(U) (Y)--(V);
      \node at (.44,.095) {$T$};
    \else
      \draw[inkL!60,line width=.8pt,densely dotted] (X)--(U) (Y)--(V);
      \draw[inkR!85!black,line width=1.05pt] (U)--(V);
      \path[focus] (Q) circle (1.93pt);
      \draw[black!80,-stealth,line width=.72pt,shorten >=3pt,shorten <=3pt] (N)--(Q);
      \node[below right,inner sep=1.2pt] at (Q) {$q$};
    \fi
    \draw[black!70,guide] (X)--(Y);
    \node[above left,inner sep=1.85pt] at (N) {$q_0$};
    \node[below,inner sep=3.3pt] at (U) {$U$};
    \node[right,inner sep=3pt] at (V) {$V$};
    \foreach \p in {U,V}\path[point] (\p) circle (1.9pt);
    \path[point] (J) circle (1.75pt);
  \fi
  \foreach \p in {X,Y,P,A,B}\path[point] (\p) circle (1.8pt);
  \path[focus] (N) circle (1.93pt);
  \foreach \p/\pos in {A/below,B/below,X/left,Y/above,P/right}
    \node[\pos] at (\p) {$\p$};
  \ifnum\i=0 \node[above] at (C) {$C$};\fi
  \node at (.50,-.25) {\ifcase\i (i) Nearest point $q_0$\or
     (ii) Prune to $T$\or (iii) Move $q_0$ to $q$\fi};
 \end{scope}
}
\end{tikzpicture}\par}
\smallskip

Apply Lemma~\ref{span} to $A,B,P,X,Y$. Retain the blue subtree $T$ joining $A,B,P$ in~(ii) and discard length $\eta$. The paths from $X,Y$ to their first points $U,V$ on $T$ each have length at most $\eta$, even if they overlap. Using the same coefficient $z$ on $UV$ as on $XY$ gives the point $q$ in~(iii). Thus
\[
 q=(1-z)U+zV,\qquad |q-q_0|\le(1-z)|U-X|+z|V-Y|\le\eta .
\]
Moving $q_0$ to $q$ increases the distance from $C$ by at most the discarded length. Lemma~\ref{chord} gives
\[
 k+l\ge\len T+\eta+|C-q_0|\ge\len T+|C-q|\ge e\cdot P+\kappa .
\]
This completes~(d). For three pairwise disjoint hulls, we still need to exclude equality in~(a) and prove the lower bound when only one adjacent pair shares a component.

\section{Three disjoint hulls}\label{triples}
\begingroup
\linespread{.96}\selectfont
\setlength{\parskip}{2.4pt plus 1pt minus 1pt}
\setlength{\abovedisplayskip}{3.5pt plus 1pt minus 1pt}
\setlength{\belowdisplayskip}{3.5pt plus 1pt minus 1pt}
\setlength{\abovedisplayshortskip}{0pt plus 1pt}
\setlength{\belowdisplayshortskip}{3pt plus 1pt minus 1pt}
\setlength{\textfloatsep}{10pt plus 2pt minus 2pt}
\setlength{\intextsep}{9pt plus 1pt minus 1pt}
In Section~\ref{corners}, a common point of two hulls let us estimate two component lengths together. For three pairwise disjoint hulls, the barrier condition gives three collinearity relations. With one adjacent pair, these reduce the problem to bounding the total length of three trees.

\begin{lemma}\label{witness}
Suppose that $E$ is an interior barrier with three components whose hulls $K,L,R$ are pairwise disjoint. There exist $K_i\in\overline{E_K}$, $L_i\in\overline{E_L}$, $R_i\in\overline{E_R}$ for $i=1,2,3$, and $a,b,c\in(0,1)$ such that
\begin{equation}\label{contact}
 \begin{aligned}
 K_1&=a L_1+(1-a)R_1,\\
 L_2&=b K_2+(1-b)R_2,\\
 R_3&=c K_3+(1-c)L_3 .
 \end{aligned}
\end{equation}
\end{lemma}
\begin{proof}
A line strictly separating $K$ from $\conv(L\cup R)$ would meet $Q$ and miss $E$. Thus $K$ meets $\conv(L\cup R)$, the union of the segments joining $L$ to $R$ by convexity.

The line of such a segment through $K$ cuts $L,K,R$ in disjoint intervals in that order. It meets each component closure, whose projection onto the normal equals that of its hull. Choose $L_1,K_1,R_1$ there. Then $K_1$ lies strictly between $L_1,R_1$. Repeat with $L$ and $R$ in the middle.
\end{proof}

Conversely, three connected sets covering the corners and containing their marks in~\eqref{contact} form a barrier (Figure~\ref{disj}). A line meeting $Q$ but missing the sets would separate one from the other two, yet that set contains a point between them.

\begin{figure}[!htbp]
\centering
\begin{tikzpicture}[x=3.55cm,y=3.55cm,font=\small,line join=round,
 witness/.style={guide,black,line width=.76pt,->,>=stealth}]
\foreach \i in {1,2,3}{
 \begin{scope}[xshift=\i*5.35cm]
  \coordinate (A) at (0,0); \coordinate (B) at (1,0);
  \coordinate (C) at (0,1); \coordinate (D) at (1,1);
  \threeArcPoints{.4}
  % The grey region is the convex hull of the two outer components.
  \ifnum\i=1
   \fill[black!9] (C)--(D)--(V)--(U)--cycle;
   \draw[black!65,thin] (C)--(U) (D)--(V);
   \fill[inkK!18] (A)--(T)--(B)--cycle;
  \fi
  \ifnum\i=2
   \fill[black!9] (A)--(B)--(D)--(Y)--cycle;
   \fill[inkL!20] (C)--(X)--(U)--cycle;
   \draw[inkL!75,thin] (C)--(U);
  \fi
  \ifnum\i=3
   \fill[black!9] (A)--(B)--(X)--(C)--cycle;
   \fill[inkR!20] (D)--(Y)--(V)--cycle;
   \draw[inkR!75,thin] (D)--(V);
  \fi
  \draw[frameQ] (A) rectangle (D);
  \drawThreeArcs{barrier}
  \node at (.5,.145) {$K$};
  \node at (.193,.82) {$L$};
  \node at (.807,.82) {$R$};
  \node[above left,inner sep=1.5pt] at (C) {$C$};
  \node[above right,inner sep=1.5pt] at (D) {$D$};
  \ifnum\i=1
   \draw[witness] (-.11,.4)--(1.11,.4);
   \foreach \p in {U,T,V}\fill (\p) circle (1.55pt);
   \node[above left,inner sep=1.8pt] at (U) {$L_1$};
   \node[above,inner sep=3.4pt] at (T) {$K_1$};
   \node[above right,inner sep=1.8pt] at (V) {$R_1$};
   \node[below left,inner sep=1.5pt] at (A) {$A$};
   \node[below right,inner sep=1.5pt] at (B) {$B$};
   \node at (.5,-.235) {(a) $L\to K\to R$};
  \fi
  \ifnum\i=2
   \draw[witness] (-.077,-.11)--(.777,1.11);
   \foreach \p in {A,U,Y}\fill (\p) circle (1.55pt);
   \node[below right,inner sep=2pt] at (A) {$K_2=A$};
   \node[left,inner sep=3pt] at (U) {$L_2$};
   \node[above left,inner sep=2pt] at (Y) {$R_2$};
   \node[below right,inner sep=1.5pt] at (B) {$B$};
   \node at (.5,-.235) {(b) $K\to L\to R$};
  \fi
  \ifnum\i=3
   \draw[witness] (1.077,-.11)--(.223,1.11);
   \foreach \p in {B,V,X}\fill (\p) circle (1.55pt);
   \node[below left,inner sep=2pt] at (B) {$K_3=B$};
   \node[right,inner sep=3pt] at (V) {$R_3$};
   \node[above right,inner sep=2pt] at (X) {$L_3$};
   \node[below left,inner sep=1.5pt] at (A) {$A$};
   \node at (.5,-.235) {(c) $K\to R\to L$};
  \fi
 \end{scope}
}
\end{tikzpicture}
\caption{The three lines of Lemma~\ref{witness} for Figure~\ref{example}(b). The hulls are pairwise disjoint. Each coloured hull touches the convex hull of the other two (grey) at a single point, $K_1=T$ in (a), $L_2=U$ in (b) and $R_3=V$ in (c). In~\eqref{contact}, $a=1/2$ and $b=c=3/5$.}\label{disj}
\end{figure}
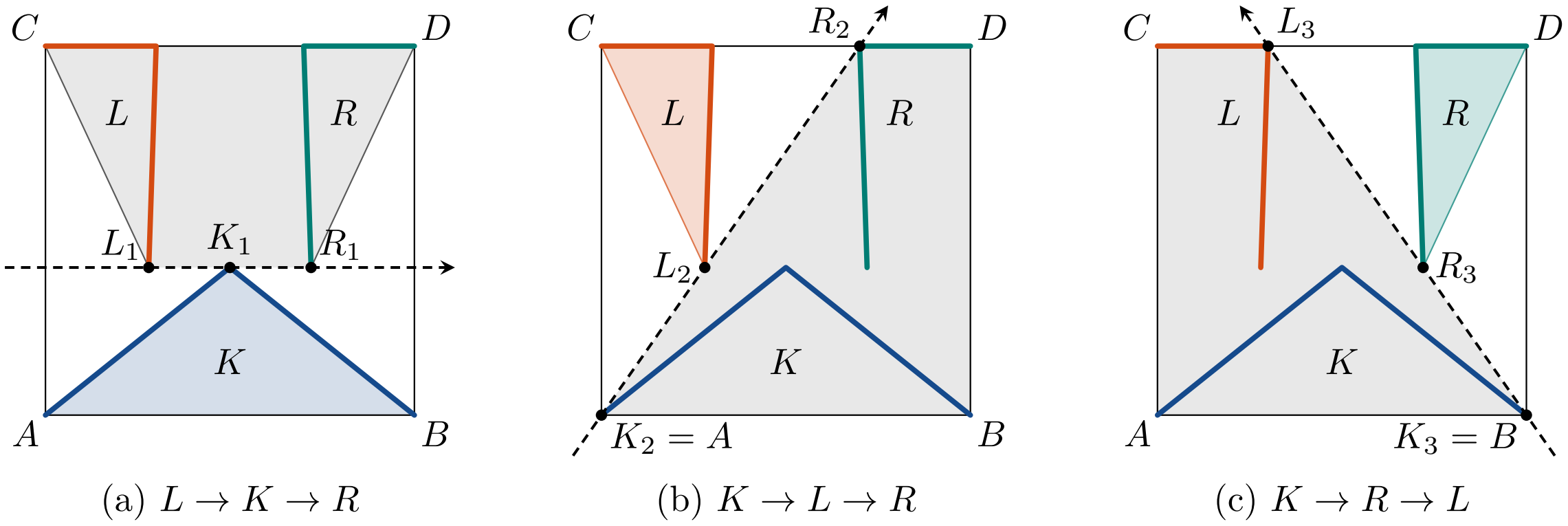

\subsection{Strictness for an opposite pair}\label{strictopposite}
If one component contains opposite corners, Section~\ref{simple} gives the bound $\Lambda$. We now rule out equality for three pairwise disjoint hulls.

Each component has positive length. For instance, $E_K$ must meet every sufficiently small parallel translate of a line strictly separating $L$ and $R$, so its projection onto the normal has positive length.

Suppose $A,D\in E_K$. By~\eqref{diagwidth} the widths along $m$ satisfy
\[
 k+l+r\ge\kappa+w_K+w_L+w_R\ge\kappa+\sqrt2=\Lambda .
\]
Equality forces $w_L=l>0$, $w_R=r>0$ and $w_K=k-\kappa\ge\sqrt2-\kappa>0$. The intervals cover the projection of $Q$ and have total length $\sqrt2$, so they tile it end to end, say $[x_0,x_1],[x_1,x_2],[x_2,x_3]$ with $x_0<x_1<x_2<x_3$. Choose the line from Lemma~\ref{witness} on which the hull with the leftmost projection lies between the other two. The outer marks project into $[x_1,x_2]$ and $[x_2,x_3]$, so the middle mark projects strictly beyond $x_1$, a contradiction.

\subsection{An adjacent pair and three disjoint hulls}
For $A,B\in E_K$, $C\in E_L$ and $D\in E_R$, number the entries in each list from zero.
\begin{equation}\label{leaves}
    (A,B,K_1,K_2,K_3),\qquad(C,L_1,L_2,L_3),\qquad(D,R_1,R_2,R_3).
\end{equation}
Thus leaf $2$ denotes $K_1,L_2,R_2$, respectively.

By Lemma~\ref{span}, each list can be spanned by a tree no longer than its component. It suffices to bound the sum of the three lengths from below. We retain only the corners and the relations~\eqref{contact}, allowing all other points to lie anywhere in the plane.

\begin{proposition}\label{finite}
Suppose that the nine marks satisfy~\eqref{contact} with $0<a,b,c<1$. Let $T_K,T_L,T_R$ be trees with trivalent internal vertices and leaf lists~\eqref{leaves}. Then
\[
          \len T_K+\len T_L+\len T_R\ge\Lambda .
\]
The inequality is strict if $L_2\ne C$ and $R_3\ne D$.
\end{proposition}

We prove Proposition~\ref{finite} in Sections~\ref{forces}--\ref{rotation}. Here is its application.

\begin{proposition}\label{bound}
Every interior barrier for $Q$ with at most three components has length at least $\Lambda$. If it has three components with pairwise disjoint hulls, its length is strictly greater than $\Lambda$.
\end{proposition}
\begin{proof}[Proof assuming Proposition~\ref{finite}]
By Sections~\ref{corners} and~\ref{strictopposite}, only disjoint hulls with lists~\eqref{leaves} remain. In Lemma~\ref{witness}, $L_2$ lies strictly between $K_2,R_2$, so it cannot be the extreme point $C$. Likewise $R_3\ne D$. Lemma~\ref{span} and Proposition~\ref{finite} give
\[
        \Hone(E)=k+l+r\ge\len T_K+\len T_L+\len T_R>\Lambda .
\]
The classical barrier $\mathcal B$ attains the lower bound.
\end{proof}

\section{Forces on the three trees}\label{forces}
Fix $a,b,c\in(0,1)$ and the tree types in Proposition~\ref{finite}. We must eliminate the unknown positions of the junctions and the nine marks. Balancing forces on each tree eliminates its junctions by Lemma~\ref{work}. The relations~\eqref{contact} let us cancel the work at the marks across the three trees, leaving only the work at the corners.

Mantis Discovery~\cite[Propositions~4.1--4.2 and Appendix~A]{Mantis} used forces to cancel convex combinations at hull contacts. Here changing the force at a middle mark affects cuts on both other trees.

\linespread{.95}\selectfont
\setlength{\parskip}{1.55pt plus 1pt minus .6pt}
\setlength{\abovedisplayskip}{3.0pt plus 1pt minus 1pt}
\setlength{\belowdisplayskip}{3.0pt plus 1pt minus 1pt}
\subsection{Deriving the force assignment}
Taking the scalar product of the first relation in~\eqref{contact} with $f$ gives
\[
 f\cdot K_1+(-af)\cdot L_1+\bigl(-(1-a)f\bigr)\cdot R_1=0 .
\]
Thus the forces $f,-af,-(1-a)f$ do zero total work. Choose $f,g,h$ freely at $K_1,L_2,R_3$. The coefficients in each relation determine the two compensating forces. In this sense $f,g,h$ are Lagrange multipliers for~\eqref{contact}.

Balance fixes the forces at $C,D$ and, once we choose $X$ at $A$, also at $B$. Put $u=1-a$, $v=1-b$, $d=1-c$. In the order of~\eqref{leaves} the forces are
\begin{equation}\label{array}
\begin{array}{c|ccccc}
 &0&1&2&3&4\\ \midrule
 T_K&X&B_*& f&-b g&-c h\\
 T_L&C_*&-a f&g&-d h&\\
 T_R&D_*&-u f&-v g&h&
\end{array}
\end{equation}
where
\begin{equation}\label{balance}
 B_*=-X-f+bg+ch,\qquad
 C_*=af-g+dh,\qquad
 D_*=uf+vg-h .
\end{equation}
For example, the forces at $K_1,L_1,R_1$ appear in columns $2,1,1$ of the respective rows of~\eqref{array}. The forces in each row sum to zero. Across rows, the forces and their work cancel on each triple of marks, even when marks coincide. The four corner forces therefore sum to zero and account for all the work. Since $A=(0,0)$, in Cartesian coordinates
\begin{equation}\label{workcart}
 W=B_*\cdot B+C_*\cdot C+D_*\cdot D
  =(B_*+D_*)_x+(C_*+D_*)_y .
\end{equation}

Both $W$ and the cut sums $S_j$ are linear in the eight coordinates of $X,f,g,h$. The best bound from~\eqref{array} is the value of the second-order cone program
\[
 \max_{X,f,g,h\in\R^2} W
 \qquad\text{subject to}\qquad |S_j|\le1\quad\text{for every edge }j .
\]
The feasible set is closed, contains zero and is bounded since all four vectors are leaf forces. For the lower bound any feasible choice with $W\ge\Lambda$ suffices. Indeed, Lemma~\ref{work} gives
\[
        \len T_K+\len T_L+\len T_R\ge W\ge\Lambda .
\]
One choice can thus serve several tree types without maximizing $W$ for each.

\subsection{Which cuts have to be checked?}\label{edgechecks}
Leaf cuts require only the individual force bounds. For internal cuts write $K_{ij},L_{ij},R_{ij}$ for the sums in columns $i,j$ of the respective rows of~\eqref{array}. For instance, $K_{03}=X-bg$ combines the forces at $A,K_2$.

Each four-leaf tree has one internal cut, with opposite sums on the two sides. Checking the pair omitting leaf $0$ ($12,13$ or $23$) in each of the last two rows covers all nine choices of $T_L,T_R$.

The three junctions of $T_K$ form a path. Each internal cut isolates the two leaves at one end, an \emph{end pair}. Five choices of the middle leaf and three pairings of the remaining leaves give $15$ types of $T_K$, hence $15\cdot3\cdot3=135$ triples of trees. Zero-length edges allow degenerate drawings.

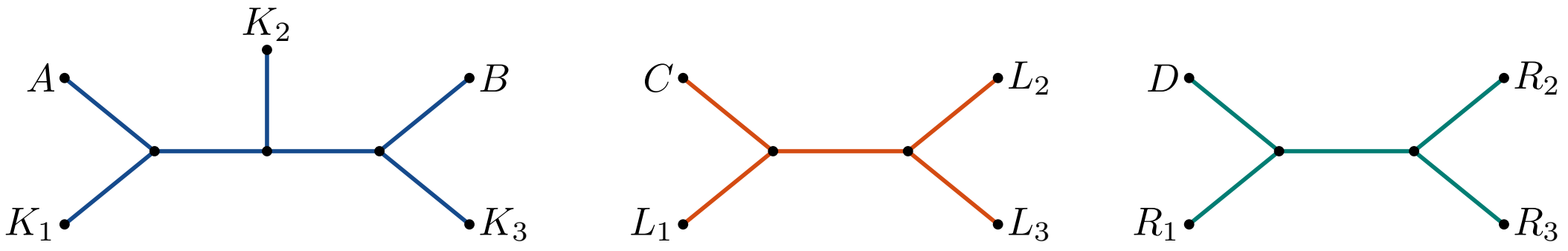
\begin{figure}[htbp]
\centering
\begin{tikzpicture}[x=1cm,y=1cm,font=\small,semithick]
  \draw[branch,inkK] (0,.65)--(.8,0)--(0,-.65) (.8,0)--(2.8,0)
   (3.6,.65)--(2.8,0)--(3.6,-.65) (1.8,0)--(1.8,.9);
  \foreach \x/\y in {.8/0,1.8/0,2.8/0}\fill (\x,\y) circle (1.3pt);
  \foreach \x/\y/\z/\a in {0/.65/A/left,0/-.65/K_1/left,3.6/.65/B/right,
              3.6/-.65/K_3/right,1.8/.9/K_2/above}
     \fill (\x,\y) circle (1.3pt) node[\a,inner sep=2pt] {$\z$};
  \foreach \s/\v/\w/\ink in {5.5/L/C/inkL,10/R/D/inkR}{
   \begin{scope}[xshift=\s cm]
    \draw[branch,draw=\ink] (0,.65)--(.8,0)--(0,-.65) (.8,0)--(2,0)
      (2.8,.65)--(2,0)--(2.8,-.65);
    \foreach \x in {.8,2}\fill (\x,0) circle (1.3pt);
    \foreach \x/\y/\z/\a in {0/.65/\w/left,0/-.65/\v_1/left,2.8/.65/\v_2/right,
                            2.8/-.65/\v_3/right}
      \fill (\x,\y) circle (1.3pt) node[\a,inner sep=2pt] {$\z$};
   \end{scope}
  }
\end{tikzpicture}
\caption{One choice of the labelled trees. The end pairs of $T_K$ are $02$ and $14$. Both $T_L$ and $T_R$ have split $01\mid23$.}\label{figtrees}
\end{figure}

The internal cut sums in Figure~\ref{figtrees} are
\[
 K_{02}=X+f,\qquad K_{14}=B_*-ch,\qquad
 L_{23}=g-dh,\qquad R_{23}=h-vg .
\]
Swap the leaves $K_1,K_2$ on $T_K$, keeping each force with its label. The forces still balance, but the first cut now requires $|X-bg|\le1$ in place of $|X+f|\le1$.

Why not check all ten pairs on $T_K$? Even three of these cuts can force $W<\Lambda$. For $a=1/2$, $b=c=9/10$, equations~\eqref{array} and~\eqref{balance} give
\[
 C_*+D_*=-K_{01},\qquad
 2(B_*+D_*)=K_{14}-K_{03}+\tfrac15(g-h).
\]
If $K_{01},K_{03},K_{14}$ and $g,h$ lie in the unit disk, then $|C_*+D_*|\le1$ and $|B_*+D_*|\le6/5$. Thus $W\le11/5<\Lambda$ by~\eqref{workcart}. After the swap, the end pairs are $03$ and $14$. Imposing the additional constraint on $01$, which does not occur in this tree, would force $W<\Lambda$ in this example. We therefore tailor the forces to the two end pairs of each tree.

\subsection{The three families}
Each force assignment in Sections~\ref{six}--\ref{rotation} covers all nine choices of $T_L,T_R$, so we need only classify the 15 types of $T_K$. Balancing the forces at opposite corners in pairs (Section~\ref{six}) keeps seven of the ten possible sums $K_{ij}$ in the unit disk for all $a,b,c\in(0,1)$. We classify the trees $T_K$ according to which of the remaining pairs $01,23,24$ occur at their ends.

On $T_K$, the pair $01$ leaves $23,24$ or $34$ as the other end pair. Without $01$, the pair $23$ permits $04$ or $14$, and $24$ permits $03$ or $13$. Since $23,24$ share a leaf they cannot occur together. The remaining $15-3-4=8$ types avoid all three pairs.

\begin{center}
\small
\begin{tabular}{@{}lcl@{}}
\toprule
End pairs of $T_K$ & Number of types & Work achieved\\ \midrule
None of $01,23,24$ occurs & 8 & $W>\Lambda$\\
$01$ occurs & 3 & $W=1+\sqrt3$\\
$01$ is absent and $23$ or $24$ occurs & 4 & $W\ge\Lambda$\\
\bottomrule
\end{tabular}
\end{center}

For example, swapping the leaves $K_1$ and $K_2$ in Figure~\ref{figtrees} gives end pairs $03$ and $14$. This tree belongs to the first family, for which Section~\ref{six} establishes the bound without imposing $|K_{01}|\le1$.

In the last family, even when $W=\Lambda$, every cut sum on one of the trees $T_L,T_R$ has norm strictly less than one. Under the hypotheses for strictness in Proposition~\ref{finite}, that tree has positive length, so Lemma~\ref{work} gives a strict length inequality (Section~\ref{gainestimate}).

Reflect in $x=1/2$ and interchange the last two trees and the last two triples in~\eqref{contact}. This sends $(a,b,c)$ to $(1-a,c,b)$, permutes the first row by $(0\ 1)(3\ 4)$ and exchanges the hypotheses $L_2\ne C$, $R_3\ne D$ for strictness.

In the first family we balance opposite corners in pairs. In the second we use the forces at a Steiner point for the common junction of $A,B$. Since reflection exchanges $23,24$, the other pair can be taken as $23$ or $34$. In the last family we take $23$ with $04$ or $14$. A cut on $T_L$ may require a correction followed by a common rotation.

Recall $t=\sqrt3/2$ and use subscripts $1,2$ for coordinates in the orthonormal basis $e,m$ of Section~\ref{corners}. Here $B,C,D$ have coordinates $(1,1)/\sqrt2,(1,-1)/\sqrt2,(\sqrt2,0)$. Corner balance gives
\begin{equation}\label{workdiag}
 \begin{aligned}
 \sqrt2 W
 &=B_{*,1}+C_{*,1}+2D_{*,1}+B_{*,2}-C_{*,2}\\
 &=-X_1+D_{*,1}+B_{*,2}-C_{*,2}.
 \end{aligned}
\end{equation}
Only the component of each corner force along its diagonal contributes.

\par\endgroup
\section{Balancing opposite corners}\label{six}
\begingroup
\enlargethispage{1.0\baselineskip}
\linespread{.97}\selectfont
\setlength{\parskip}{2.4pt plus 1pt minus 1pt}
\setlength{\abovedisplayskip}{4.2pt plus 1pt minus 1pt}
\setlength{\belowdisplayskip}{4.2pt plus 1pt minus 1pt}
\setlength{\abovedisplayshortskip}{0pt plus 1pt}
\setlength{\belowdisplayshortskip}{3pt plus 1pt minus 1pt}
\setlength{\textfloatsep}{11pt plus 2pt minus 2pt}
\setlength{\intextsep}{10pt plus 1pt minus 1pt}
Suppose neither end pair belongs to $\{01,23,24\}$. We balance the forces on each diagonal by taking $D_*=-X$ and $C_*=-B_*$. The two terms for each diagonal in~\eqref{workdiag} are then equal, so $W=\sqrt2(-X_1+B_{*,2})$. To vary the two terms independently, take in the $(e,m)$ basis
\[
 f=(\alpha,-\beta),\qquad g=(0,G),\qquad h=(-F,0)
\]
with positive parameters. Solving~\eqref{balance} now gives
\[
 X=(-u\alpha-F,u\beta-vG),\qquad
 B_*=(-a\alpha+dF,a\beta+G).
\]
Increasing $F$ raises $-X_1$ but shifts $B_{*,1}$ across $[-a\alpha,-a\alpha+F]$ as $d$ runs from $0$ to $1$. At $d=0$, $|B_{*,1}|=a\alpha$ for every $F$. We therefore take $F=2a\alpha$, the largest value that keeps $|B_{*,1}|\le a\alpha$ throughout the interval. Similarly $|X_2|\le u\beta$ allows $G=2u\beta$.

Write $j=a\alpha$, $w=u\beta$, $x=\alpha+j$, $y=\beta+w$. Then
\[
 X=(-x,(2b-1)w),\quad B_*=((1-2c)j,y),\quad
 g=(0,2w),\quad h=(-2j,0).
\]
As $b,c$ vary, $X$ traces a vertical segment and $B_*$ a horizontal one. Each has a cut sum as one endpoint, $K_{03}=(-x,-w)$ and $K_{14}=(j,y)$, respectively. Placing these endpoints on the unit circle puts the others there by symmetry and gives
\[
 \begin{pmatrix}(1+a)^2&u^2\\ a^2&(1+u)^2\end{pmatrix}
 \binom{\alpha^2}{\beta^2}=\binom{1}{1}.
\]
Writing $p=au$, the determinant is $4(1+p)$. Hence
\[
 \alpha=\frac{\sqrt{1+2u}}{2\sqrt{1+p}},\qquad
 \beta=\frac{\sqrt{1+2a}}{2\sqrt{1+p}} .
\]
Substitution gives
\begin{equation}\label{rect}
 x^2+w^2=y^2+j^2=1,\qquad
 4(j^2+w^2)=\alpha^2+\beta^2=\frac1{1+p}.
\end{equation}
These identities bound the corner forces and give $|f|^2=|g|^2+|h|^2\le1$, covering all leaves. For internal cuts use rectangles. For example, $K_{04}=(-x+2cj,(2b-1)w)$ lies in $[-x,x]\times[-w,w]$ since $j\le x$. For $K_{02}$ the second coordinate has magnitude at most $w+\beta=y$.

In Table~\ref{pairs}, a bound $(r,s)$ places the cut sum in the rectangle $[-r,r]\times[-s,s]$. For each of the three rectangles, \eqref{rect} gives $r^2+s^2\le1$. Thus all four vertices lie in the unit disk, and by convexity so does the whole rectangle.

\begin{table}[!htbp]
\caption{Bounds for the pair sums when none of $01,23,24$ occurs.}\label{pairs}
\centering
\small
\renewcommand{\arraystretch}{1.12}
\begin{tabular*}{.963\linewidth}{@{\extracolsep{\fill}}lll@{\hspace{2.5em}}lll@{}}
\toprule
Sum & Coordinates & Bounds & Sum & Coordinates & Bounds\\
\cmidrule(r{2.5em}){1-3}\cmidrule{4-6}
$K_{02}$ & $(-j,(2b-1)w-\beta)$ & $(j,y)$ & $L_{12}$ & $(-j,y)$ & $(j,y)$\\
$K_{03}$ & $(-x,-w)$ & $(x,w)$ & $L_{13}$ & $((2d-1)j,a\beta)$ & $(j,y)$\\
$K_{04}$ & $(-x+2cj,(2b-1)w)$ & $(x,w)$ & $L_{23}$ & $(2dj,2w)$ & $(2j,2w)$\\
$K_{12}$ & $(x-2cj,w)$ & $(x,w)$ & $R_{12}$ & $(-u\alpha,(1-2v)w)$ & $(x,w)$\\
$K_{13}$ & $((1-2c)j,y-2bw)$ & $(j,y)$ & $R_{13}$ & $(-x,w)$ & $(x,w)$\\
$K_{14}$ & $(j,y)$ & $(j,y)$ & $R_{23}$ & $(-2j,-2vw)$ & $(2j,2w)$\\
$K_{34}$ & $(2cj,-2bw)$ & $(2j,2w)$ & & & \\
\bottomrule
\end{tabular*}
\end{table}

Finally~\eqref{workdiag} gives $W=\sqrt2(x+y)$. We have
\[
 x^2+y^2=2-\frac1{4(1+p)}>\frac74,\qquad
 x^2y^2\ge x^2+y^2-1>\frac34 .
\]
The second estimate uses $(1-x^2)(1-y^2)\ge0$. Thus $(x+y)^2>7/4+\sqrt3=(1+t)^2$ and $W>\sqrt2(1+t)=\Lambda$.

The exclusions are necessary for this assignment. For $a=1/2$ we have $\alpha=\beta=\sqrt{2/5}$. As $b,c\to1$, the sums $K_{01},K_{23},K_{24}$ tend respectively to $\alpha(-2,2),\alpha(1,-2),\alpha(2,-1)$, all outside the unit disk.

\section{When the bottom corners share a junction}\label{seven}
Suppose $01$ is an end pair. In Cartesian coordinates~\eqref{workcart} gives $W=(B_*+D_*)_x-(K_{01})_y$. Since $|K_{01}|\le1$, the vertical contribution reaches its upper bound of one only at $K_{01}=(0,-1)$. Splitting the vertical load equally between $A,B$ leaves room for a horizontal component of magnitude $t=\sqrt3/2$. Put
\[
 Y=(0,1),\qquad V=(t,1/2),\qquad U=Y-V=(-t,1/2).
\]
Take $-U$ at $B$ to maximize its horizontal contribution, leaving $-V$ at $A$. These forces and the balancing force $Y$ make angles of $120^\circ$ with one another, regardless of the edge directions. Reflecting the bottom forces across a horizontal line gives the top forces. Thus
\begin{equation}\label{steinerforces}
 X=-V,\qquad B_*=-U,\qquad C_*=U,\qquad D_*=V .
\end{equation}
These corner forces give $W=1+2t=1+\sqrt3>\Lambda$. It remains to choose the forces at the nine marks so that every cut sum has norm at most one. Balance leaves one free vector $Z$. For fixed $a,b$ we choose $Z$ at $c=0$ and $c=1$ and interpolate. Convexity then gives many of the bounds. The cut $R_{13}$ guides our choice of endpoints and requires a separate estimate.

We shall repeatedly use the parallelogram bound
\begin{equation}\label{para}
 |sV-rY|\le1\qquad(0\le r,s\le1),
\end{equation}
since the four vertices are $0,V,-Y,-U$.

\subsection{One free vector}
By~\eqref{steinerforces} the first two equations of~\eqref{balance} become
\[
        f=Y+bg+ch,\qquad g-dh=af-U .
\]
The third follows by balance, leaving one free vector. Write $f=Y+bZ$ and put
\[
 N=af-U,\qquad H=Z-N,\qquad n=b+c-bc .
\]
Solving $bg+ch=bZ$ and $g-dh=N$ gives
\begin{equation}\label{gh}
              g=Z-\frac{c}{n}H,\qquad h=\frac{b}{n}H .
\end{equation}
Since $n=b+cv=c+bd\ge\max\{b,c\}$, $g$ lies between $Z,N$ and $h$ between $0,H$. These definitions simplify two cut sums. We have $K_{34}=-bg-ch=-bZ$ and $L_{23}=g-dh=N$.

For this and the next section set
\begin{equation}\label{parameters}
 \ell=1-ab,\qquad\gamma=\frac u\ell,\qquad z=\frac v\ell,\qquad \rho=b\gamma .
\end{equation}
These numbers lie in $(0,1)$ and satisfy
\[
 \gamma+az=1,\qquad z+\rho=1,\qquad v\gamma=uz,\qquad \gamma-u=a\rho .
\]
In particular $H=\ell Z-V+uY$.

\subsection{Choosing the endpoints}
For fixed $a,b$, the formulas in~\eqref{gh} extend to $c=0,1$ since $n\ge b>0$. We use the simpler expressions for $g,h$ at these endpoints to choose $Z$ and then interpolate.

\emph{At $c=0$}, $g=Z$, so $|R_{13}|=|-V+vg|\le1$ becomes
\begin{equation}\label{diskR}
              2V\cdot Z\ge v|Z|^2.
\end{equation}
Write $Z=uP$. Putting $P,Y+P$ in the unit disk keeps $Z,f=Y+buP$ there by convexity. On the perpendicular bisector of the segment joining $0$ to $-Y$, take $P=(r,-1/2)$ with $|r|\le t$. Choosing $2V\cdot P=v$ gives $2V\cdot Z=uv\ge v|Z|^2$ and
\[
         Z=P_0=u\bigl(t(1+2v)/3,-1/2\bigr).
\]

\emph{At $c=1$}, $g=N$ and $h=bH$. If $h=-rV$ with $0\le r\le1$, both $R_{12}=-V-h$ and $K_{23}=Y+h$ have norm at most one by~\eqref{para}. To direct $H$ along $-V$, cancel its $uY$ term by taking
\[
        Z=\gamma(sV-Y),\qquad H=-(1-us)V,\qquad 0\le s\le1/2 .
\]
For the bound on $N$ below we want $2bs\le z$. To control $R_{13}$ for intermediate $c$ we will need $2V\cdot Z=\gamma(2s-1)\ge-b\gamma$ at $c=1$, or $s\ge v/2$. Taking $s=v/2$ meets both requirements since $bv\le z$.

We thus take
\begin{equation}\label{interpolation}
        P_1=\gamma(vV/2-Y),\qquad Z=dP_0+cP_1 .
\end{equation}
Convexity applies directly to $Z,f,N,H$, all affine in $c$. For $g,h$ the weights in~\eqref{gh} also vary, so we must use the segment bounds for each $c$.

\subsection{Endpoint bounds}
Subscripts $0,1$ denote the endpoints $Z=P_0,P_1$. Bounds on $Z$ and $N$ control the cuts $K_{34},L_{23}$ and, by~\eqref{gh}, the leaf force $g$. The leaf force $f$ must satisfy $|f|\le1$. We also bound $|f-V|$ since $R_{23}=u(f-V)-aV$ lies between $f-V$ and $-V$. All four vectors $Z,N,f,f-V$ are affine in $c$, so it suffices to check these bounds at the endpoints. By construction and~\eqref{para}, $|P_0|\le u$, $|P_1|\le\gamma$ and $|f_0|\le1$. Also
\[
 f_1=zY+\frac{\rho v}{2}V,\qquad z+\frac{\rho v}{2}\le1.
\]
Thus $|f|\le1$. For $|f-V|\le1$ use~\eqref{para} on $f_1-V$ and $2V\cdot f_0=1+buv\ge1\ge|f_0|^2$ at $f_0$.

Expanding $N_0=V-uY+abP_0$ with $2V\cdot P_0=uv$, $2Y\cdot P_0=-u$ and $|P_0|\le u$ gives
\[
 \begin{aligned}
 |N_0|^2-1
 &=-au+ab(uv+u^2)+a^2b^2|P_0|^2\\
 &\le au[-1+b(v+u+abu)]\le0 .
 \end{aligned}
\]
Here $u+abu\le1-a^2$ and $b(1+v)=1-v^2$. For $Z=\gamma(sV-Y)$ we have $N=(1+ab\gamma s)V-\gamma Y$. At $s=v/2$, $2bs\le z$ gives $\eta=ab\gamma s\le a\gamma z/2=\gamma(1-\gamma)/2$. Hence
\[
 |N_1|^2-1=\eta(2-\gamma+\eta)-\gamma(1-\gamma)\le0,
\]
as $\eta\le\gamma$. This proves $|N|\le1$.

\subsection{The remaining cuts}
To bound $K_{23}=Y+ch=Y+\tau H$, where $\tau=bc/n\le c$, it suffices to find $J_0>0$ such that
\[
       |H|^2\le J_0,\qquad 2Y\cdot H\le-cJ_0 .
\]
Indeed, these bounds give
\[
       |Y+\tau H|^2=1+2\tau Y\cdot H+\tau^2|H|^2
          \le1-\tau(c-\tau)J_0\le1 .
\]
Put $J_0=1-uv/2$. Substitution yields
\[
 H_0=\left(-t\left[1-\ell u(1+2v)/3\right],-a(1-bu)/2\right),
 \qquad H_1=-J_0V.
\]
Since $0<J_0<1$, $|H_1|^2\le J_0$. For $H_0$ use $(1-r)^2\le1-r$ on $[0,1]$ to get
\[
 |H_0|^2\le\frac34\left[1-\ell u(1+2v)/3\right]+\frac{a^2}{4}
 \le1-\frac u4(\ell+1+a)\le J_0 ,
\]
since $\ell+1+a\ge2v$. Convexity gives $|H|^2\le J_0$. Also $2Y\cdot H_0=-a(1-bu)\le0$ and $2Y\cdot H_1=-J_0$, so $2Y\cdot H\le-cJ_0$. Thus $|h|\le(b/n)\sqrt{J_0}\le1$, and $|g|\le1$ by~\eqref{gh}. This covers all leaves.

\subsubsection*{The tree $T_K$} We have $K_{01}=-Y$, $K_{34}=-bZ$. The estimate above covers $K_{23}$. Reflection reduces the case with end pairs $01,24$ to that with $01,23$.

\subsubsection*{The tree $T_L$} We have $L_{23}=N$, $L_{13}=-U-g$, $L_{12}=-U+dh$. Since $U+g$ lies between $U+N=af$ and $U+Z$, it remains to bound
\[
 U+P_0=(-t[1-u(1+2v)/3],a/2),\qquad
 U+P_1=(1-\gamma)Y-(1-\gamma v/2)V.
\]
The first norm is at most one by coordinates, the second by~\eqref{para}. For $L_{12}$ interpolate between $-U$ and $-U+H$. At $P_0$ the latter is $\ell P_0-aY$, of norm at most $\ell u+a\le1$. At $P_1$ it is $(1-J_0)V-Y$, covered by~\eqref{para}.

\subsubsection*{The tree $T_R$} For $R_{12}=-V-h$, both $V+H_1=(1-J_0)V$ and $V+H_0=uY+\ell P_0=u[(1-\ell)Y+\ell(t(1+2v)/3,1/2)]$ lie in the unit disk. Hence so does $V+h$. For $R_{23}=-V+uf$ use $|V-f|\le1$ and convexity.

Finally $|R_{13}|\le1$ requires $g\in\mathcal D_v=\{Z':|V-vZ'|\le1\}$, or $2V\cdot g\ge v|g|^2$ by~\eqref{diskR}. We have $P_0\in\mathcal D_v$, but $P_1$ lies outside this disk since $2V\cdot P_1=-b\gamma<0$. The constraint applies to $g$, which equals $N_1$ when $Z=P_1$ at $c=1$. For $0<c<1$, the weight of $P_1$ in $g=(bdZ+cN)/n$ is $bd$ times that of $N$. Grouping them gives a convex combination of two points in $\mathcal D_v$.
\[
              g=\frac{bd^2}{n}P_0+\frac{c(1+bd)}{n}\,
                   \frac{N+bdP_1}{1+bd}.
\]
The coefficients sum to one since $bd^2+c(1+bd)=n$. For $I=N+bdP_1$ we have $|I|\le1+bd$, so $2V\cdot I\ge v(1+bd)$ suffices. Our choice of $s$ gives $2V\cdot Z\ge-b\gamma$. Hence
\[
   2V\cdot N=2-u+2abV\cdot Z\ge2-u-ab^2\gamma=1+a(1-b^2\gamma)\ge1 .
\]
It follows that
\[
             2V\cdot I\ge1-b^2d\gamma\ge1-b^2=v(1+b)\ge v(1+bd).
\]
Thus $I/(1+bd)\in\mathcal D_v$, so $g\in\mathcal D_v$ by convexity. This settles all types with end pair $01$.

\section{The last four types and a common rotation}\label{rotation}
After reflection if necessary, the end pairs are $23$ and either $04$ or $14$. Use the diagonal basis $(e,m)$ and the parameters in~\eqref{parameters}. The classical barrier in Figure~\ref{example}(a) suggests corner forces that attain the target $\sqrt2 W=T=\sqrt2\Lambda=2+\sqrt3$. To satisfy the competing constraints on $R_{13}$ and $L_{23}$, we adjust $L_{23}$ while keeping $R_{13}$ fixed. We then recover any loss $\Delta$ in the scaled work $\sqrt2 W$ by rotating all the forces together, preserving every cut norm (Figure~\ref{fig-turn}).

\subsection{Two cut sums on the unit circle}
In Figure~\ref{example}(a) the unit vectors from $S$ towards $A,B,C$ are $(-1,0),(1/2,t),(1/2,-t)$. They balance and their work equals the tree length. The segment $DM$ contributes $(1,0)$ at $D$ and $(-1,0)$ at $M$. Since $M=(B+C)/2$, dividing the latter force equally between $B,C$ preserves the work and gives
\[
     X=(-1,0),\qquad B_*=(0,t),\qquad C_*=(0,-t),\qquad D_*=(1,0).
\]
The scaled work is $1+1+t+t=T$. Varying $B_{*,1}$ and $C_{*,1}$ by opposite amounts preserves balance and, by~\eqref{workdiag}, work.

Keep $X=(-1,0)$ and take $h$ along the first coordinate axis so that $K_{14}=B_*-ch$ retains the second coordinate of $B_*$. To cover both types, bound $K_{23},K_{14}$ simultaneously and check $K_{04}$ later. Since $K_{23}+K_{14}=-X=(1,0)$, writing $K_{14}=(r,s)$ gives
\[
       s^2\le1-\max\{r^2,(1-r)^2\}\le3/4 .
\]
Retaining $s=B_{*,2}=t$ forces equality and hence $r=1/2$. Thus
\begin{equation}\label{unitpair}
       K_{14}=(1/2,t),\qquad K_{23}=(1/2,-t).
\end{equation}

To accommodate the other cuts, shorten the force at $D$ by $\Delta\ge0$. Write
\[
       D_*=(1-\Delta,0),\qquad h=(-\mu,0).
\]
Then $K_{23}=f-bg$, $K_{14}=B_*-ch$ and corner balance give
\begin{equation}\label{cornerforces}
 \begin{aligned}
 f&=(1/2,-t)+bg,\\
 B_*&=(1/2-c\mu,t),\qquad C_*=(c\mu-1/2+\Delta,-t).
 \end{aligned}
\end{equation}
At $\Delta=0$ these corner forces have the form in Mantis Discovery~\cite[(35)]{Mantis}, with the transverse basis vector reversed. By~\eqref{workdiag}, $\sqrt2 W=T-\Delta$.

Substituting $f$ into $D_*=uf+vg-h$ gives
\[
       (1-\Delta,0)=u(1/2,-t)+\ell g+(\mu,0),
\]
because $ub+v=\ell$. Thus $g_2=\gamma t$. Setting $g_1=\gamma p$ gives
\begin{equation}\label{remaining}
  g=\gamma(p,t),\qquad f=(1/2+\rho p,-zt),\qquad
  \mu=1-u(1/2+p)-\Delta .
\end{equation}

\subsection{Reconciling two cut constraints}
For fixed $\Delta$, $R_{13}$ bounds $p$ from below and $L_{23}$ from above. We use the following sufficient test for the unit disk.
\begin{equation}\label{disk}
 |Y_2|\le rt,\quad |Y_1|\le1-r^2/2,\quad 0\le r\le1
 \quad\Longrightarrow\quad |Y|^2\le1-r^2(1-r^2)/4 .
\end{equation}
Indeed, $(1-r^2/2)^2+r^2t^2=1-r^2(1-r^2)/4$ since $t^2=3/4$. Thus $|Y|<1$ for $0<r<1$.

Put $\xi=uz=v\gamma$ and $\omega=a\rho=\gamma-u$. For
\[
 R_{13}=-D_*+vg=(-1+\Delta+\xi p,\xi t),
\]
the test~\eqref{disk} with $r=\xi$ requires $-1+\Delta+\xi p\ge-1+\xi^2/2$, or
\[
                         p\ge \xi/2-\Delta/\xi .
\]
Meanwhile,
\[
       L_{23}=g-dh=(\gamma p+d\mu,\gamma t).
\]
For fixed $\Delta$, $(L_{23})_1$ increases with $p$ at rate $\gamma-du=\omega+cu>0$. We therefore take equality in the lower bound on $p$. With $q=\Delta/\xi$, this gives
\begin{equation}\label{trade}
       p=\xi/2-q,\qquad \Delta=\xi q,\qquad
       \mu=\mu_0+u\rho q,\qquad \mu_0=1-u(1+\xi)/2 .
\end{equation}
Thus $R_{13}=(-1+\xi^2/2,\xi t)$ stays fixed. Increasing $q$ moves $L_{23}$ left at a cost of $\xi q$ in scaled work.

To simplify the gain estimate in Section~\ref{gainestimate}, we strengthen the upper bound on $(L_{23})_1$ from $1-\gamma^2/2$ to $1-\gamma/2$. With $\Sigma=\omega(1+\xi)$, substitution gives
\begin{equation}\label{excess}
       (L_{23})_1-(1-\gamma/2)
         =\Sigma/2-c\mu_0-(\omega+\xi+cu\rho)q .
\end{equation}
To limit the loss, take the smallest $q\ge0$ satisfying this stronger bound. Thus
\begin{equation}\label{choice}
             q=\frac{\max\{0,\Sigma/2-c\mu_0\}}{\omega+\xi+cu\rho}.
\end{equation}
Since the test is sufficient, $q$ can be positive even when $L_{23}$ starts inside the disk.

\subsection{Verification of the cuts}
Since $\Sigma\le\omega+\xi$, we have
\[
       0\le q\le \frac{\Sigma}{2(\omega+\xi)}\le\frac12,\qquad
       |p|<\frac12,\qquad 0<\mu\le1-\Delta .
\]
Here $\mu\ge \mu_0>0$ and~\eqref{remaining} gives $\mu\le1-\Delta$. Since $0<c\mu+\Delta<1$, the corner forces in~\eqref{cornerforces} lie in the unit disk, as do $g,h$ by~\eqref{remaining}. For $f$, use $|1/2+\rho p|\le(1+\rho)/2=1-z/2\le1-z^2/2$ and~\eqref{disk} with $r=z$. This covers all leaves.

\subsubsection*{The tree $T_K$} The sums $K_{23},K_{14}$ are unit vectors by~\eqref{unitpair}. The other possible sum is $K_{04}=(-1+c\mu,0)$.

\subsubsection*{The tree $T_L$} The three sums are
\[
 \begin{aligned}
 L_{12}&=(-a/2+up,t),\\
 L_{13}&=(-a/2-a\rho p+d\mu,(1-\gamma)t),\\
 L_{23}&=(\gamma p+d\mu,\gamma t).
 \end{aligned}
\]
Since $|(L_{12})_1|<(a+u)/2=1/2$, we have $|L_{12}|<1$. For $L_{13}$, use $0\le d\mu\le \mu$ and~\eqref{remaining} to get
\[
 -a(1+\rho)/2\le (L_{13})_1\le-a/2-a\rho p+\mu=1/2-\gamma p-\Delta .
\]
As $a\rho=\gamma-u$ and $|p|<1/2$, we have $|(L_{13})_1|\le(1+\gamma)/2\le1-(1-\gamma)^2/2$. Also $-\gamma/2\le(L_{23})_1\le1-\gamma/2$ by $d\mu\ge0$ and~\eqref{excess}--\eqref{choice}. Apply~\eqref{disk} with $r=1-\gamma,\gamma$, respectively.

Both bounds are strict since $0<\gamma<1$. So are all four leaf bounds, by $0<c\mu+\Delta<1$, $a,d<1$ and $|g|\le\gamma<1$. We shall use strictness on every edge of $T_L$ when $W=\Lambda$.

\subsubsection*{The tree $T_R$} Direct substitution gives
\[
 R_{12}=(-u(1/2+p),0),\quad R_{13}=(-1+\xi^2/2,\xi t),\quad
 R_{23}=(-\mu-\xi p,-\xi t).
\]
For $R_{23}$, use $\mu>0$ and $1/2+\rho p\ge z/2$ to get
\[
        -\xi/2\le \mu+\xi p=1-u(1/2+\rho p)-\Delta\le1-\xi/2 .
\]
Thus $|R_{12}|\le1$ directly, and~\eqref{disk} with $r=\xi$ bounds $R_{13},R_{23}$.

\par\endgroup
\newpage

\subsection{Recovering the loss by rotation}\label{gaintheta}
We have satisfied every cut constraint, but if $q>0$ the work falls short of $\Lambda$ by $\Delta/\sqrt2$. The cut constraints depend only on norms. The work, on the other hand, depends on the directions of the forces relative to the square.

Keep the trees and all their points fixed. Rotate every force through the same angle by multiplying its column of coordinates in the ordered basis $(e,m)$ by
\[
 Q_\theta=\begin{pmatrix}
 \cos\theta&-\sin\theta\\
 \sin\theta&\cos\theta
 \end{pmatrix}.
\]
Each cut sum $S_j$ becomes $Q_\theta S_j$, with the same norm. Balance on each tree is preserved, and the work at the marks still cancels. For example,
\[
         (Q_\theta f)\cdot\bigl(K_1-aL_1-(1-a)R_1\bigr)=0 .
\]
Only the work at the fixed corners can change. Substitution in~\eqref{workdiag} gives
\begin{equation}\label{rotwork}
 \begin{aligned}
 \sqrt2 W(\theta)&=(T-\Delta)\cos\theta+J\sin\theta,\\
 J&=X_2-D_{*,2}+B_{*,1}-C_{*,1}=1-2c\mu-\Delta .
 \end{aligned}
\end{equation}
Thus $J$ is the scaled work after a quarter-turn. It comes entirely from the first coordinates of $B_*,C_*$, which did not enter the original work. Taking $(\cos\theta,\sin\theta)$ in the direction of $(T-\Delta,J)$ gives
\begin{equation}\label{peak}
           \max_\theta\sqrt2 W(\theta)=\sqrt{(T-\Delta)^2+J^2}.
\end{equation}

\subsubsection*{An example}
\begin{figure}[!htbp]
\centering
\begin{tikzpicture}[font=\small,>=stealth]
 \begin{scope}
  \node at (2.5,3.87) {$L_{23}$ in the $(e,m)$-plane};
  \begin{scope}
   \clip (0,0) rectangle (5,3.4);
   \fill[inkL!11] (0,0) -- plot[domain=22:50,samples=64]
          ({10*cos(\x)-5.5},{10*sin(\x)-4}) -- (0,3.7) -- cycle;
   \draw[black!70,semithick] plot[domain=22:50,samples=64]
          ({10*cos(\x)-5.5},{10*sin(\x)-4});
  \end{scope}
  \draw[thin] (0,3.4)--(0,0)--(5,0);
  \foreach \x/\lab in {.5/0.6,2.5/0.8,4.5/1}{
    \draw (\x,0)--++(0,-.085) node[below,inner sep=2pt]{$\lab$};}
  \foreach \y/\lab in {1/0.5,2/0.6,3/0.7}{
    \draw (0,\y)--++(-.085,0) node[left,inner sep=2pt]{$\lab$};}
  \coordinate (init) at ({10*233/279-5.5},{10/sqrt(3)-4});
  \coordinate (done) at ({20/3-5.5},{10/sqrt(3)-4});
  \draw[->,inkL,line width=1.05pt,shorten >=1.5pt] (init)--(done);
  \fill (init) circle (1.45pt) node[right=2pt]{$q=0$};
  \fill (done) circle (1.45pt) node[below=3pt]{$q=1/3$};
 \end{scope}
 \begin{scope}[xshift=7.35cm]
  \node at (2.5,3.87) {Work $W(\theta)$ after correction};
  \draw[thin] (0,3.4)--(0,0)--(5,0);
  \foreach \x in {0,7,14,21,28}
    \draw ({5*\x/28},0)--++(0,-.085) node[below,inner sep=2pt]{$\x^\circ$};
  \foreach \y/\lab in {.765/2.60,2.805/2.68}
    \draw (0,\y)--++(-.085,0) node[left,inner sep=2pt]{$\lab$};
  \pgfmathsetmacro{\goalheight}{25.5*((2+sqrt(3))/sqrt(2)-2.57)}
  \draw[guide] (0,\goalheight) node[left=1.8pt]{$\Lambda$}--(5,\goalheight);
  \pgfmathsetmacro{\peakangle}{atan((8/9)/(2+sqrt(3)-1/18))}
  \pgfmathsetmacro{\peakwork}{sqrt(((2+sqrt(3)-1/18)^2+(8/9)^2)/2)}
  \draw[thin,densely dotted] ({5*\peakangle/28},0)--({5*\peakangle/28},{25.5*(\peakwork-2.57)});
  \draw[inkK,line width=1.05pt] plot[domain=0:28,samples=70] ({5*\x/28},{25.5*(((2+sqrt(3)-1/18)*cos(\x)+(8/9)*sin(\x))/sqrt(2)-2.57)});
  \fill (0,{25.5*((2+sqrt(3)-1/18)/sqrt(2)-2.57)}) circle (1.4pt);
  \fill ({5*\peakangle/28},{25.5*(\peakwork-2.57)}) circle (1.4pt) node[above=1.8pt]{$2.6746$};
 \end{scope}
\end{tikzpicture}
\caption{For $a=2/3$, $b=3/4$, $c=1/31$, the arrow at left shows the correction of $L_{23}$ before rotation. The shaded region is part of the unit disk. At right the work increases from $2.5997$ to its maximum at $\theta\simeq13.59^\circ$, while the cut norms stay fixed.}\label{fig-turn}
\end{figure}
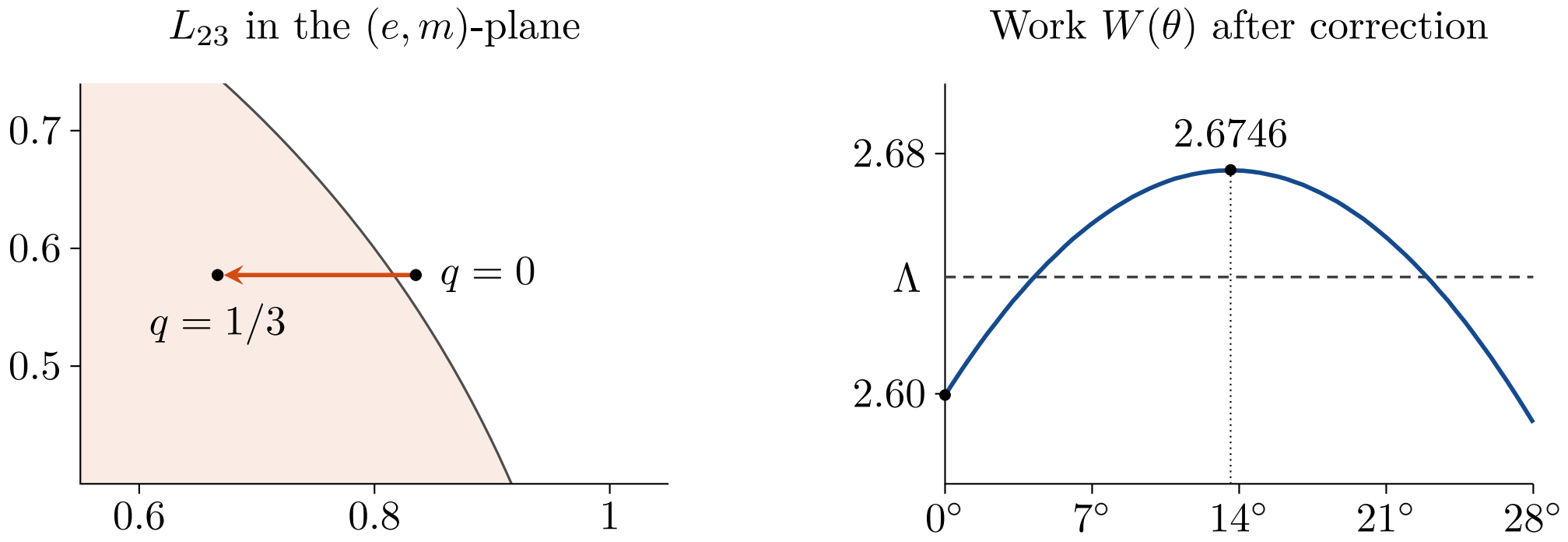

Take $a=2/3$, $b=3/4$, $c=1/31$. Then $\gamma=2/3$, $\xi=1/6$, $\omega=1/3$ and $\mu_0=29/36$. At $q=0$ the sum $L_{23}=(233/279,\sqrt3/3)$ has norm greater than one. Formula~\eqref{choice} gives $q=1/3$ and moves this sum to $(2/3,\sqrt3/3)$, inside the disk. Now $\Delta=1/18$ and $J=8/9$. Consequently
\[
 W(0)=\frac{T-1/18}{\sqrt2}<\Lambda
       <\frac{\sqrt{(T-1/18)^2+(8/9)^2}}{\sqrt2}=\max_\theta W(\theta).
\]
Figure~\ref{fig-turn} shows the two steps. First $q$ moves $L_{23}$ into the unit disk. Then the rotation increases the work without moving any cut sum out of the disk.

\subsection{The gain estimate}\label{gainestimate}
\begingroup
\linespread{.98}\selectfont
\setlength{\parskip}{2.4pt plus 1pt minus 1pt}
\setlength{\abovedisplayskip}{4.2pt plus 1pt minus 1pt}
\setlength{\belowdisplayskip}{4.2pt plus 1pt minus 1pt}
\setlength{\abovedisplayshortskip}{0pt plus 1pt}
\setlength{\belowdisplayshortskip}{3pt plus 1pt minus 1pt}
\setlength{\textfloatsep}{11pt plus 2pt minus 2pt}
\setlength{\intextsep}{10pt plus 1pt minus 1pt}
If $q=0$, then $\sqrt2 W(0)=T$. For $q>0$,~\eqref{peak} requires $J^2\ge2T\Delta-\Delta^2$. As $T<4$, it suffices to show
\begin{equation}\label{desiredgain}
                              J^2\ge8\Delta .
\end{equation}
By~\eqref{choice}, $q$ is the least correction for which $(L_{23})_1\le1-\gamma/2$. Since $q>0$, equality holds and the right side of~\eqref{excess} vanishes. We can therefore express $J=1-2c\mu-\Delta$ in terms of the same $q$ that determines the loss $\Delta=\xi q$. Using $\mu=\mu_0+u\rho q$ gives $c\mu=\Sigma/2-(\omega+\xi)q$. Put
\[
       \lambda=\frac{\xi}{\omega+\xi},\qquad y=2(\omega+\xi)q .
\]
Then $0<\lambda<1$, $0<y\le\Sigma$, and
\[
         \Delta=\lambda y/2,\qquad J=1-\Sigma+(1-\lambda/2)y.
\]
We seek $J\ge2\sqrt{\lambda y}$. The quantities $(1+\lambda)y$ and $\lambda/(1+\lambda)$ have product $\lambda y$. By the arithmetic--geometric mean inequality, it therefore suffices to show
\[
       J-(1+\lambda)y\ge\frac{\lambda}{1+\lambda}.
\]
Since $y\le\Sigma$, we have
\[
 J-(1+\lambda)y=1-\Sigma-\tfrac32\lambda y\ge1-(1+3\lambda/2)\Sigma .
\]

Cauchy--Schwarz applied to $(\sqrt u,\sqrt a)$ and $(\sqrt z,\sqrt\rho)$ gives
\[
     \sqrt{\xi}+\sqrt{\omega}
       =\sqrt{uz}+\sqrt{a\rho}\le\sqrt{(u+a)(z+\rho)}=1 .
\]
Set $x=\sqrt{\xi/\omega}$. Then $1/\omega\ge(1+x)^2$ and $\lambda=x^2/(1+x^2)$. Hence
\begin{equation}\label{sigbound}
 \frac1{\Sigma}=\frac1{\omega(1+\xi)}
 \ge\frac{1-\xi}{\omega}
 =\frac1\omega-x^2
 \ge 1+2x
 \ge 1+4\lambda ,
\end{equation}
where $1+x^2\ge2x$ gives the last step. Since $(1+\lambda)(1+3\lambda/2)\le1+4\lambda$ for $0<\lambda<1$,
\[
 1-(1+3\lambda/2)\Sigma\ge\frac{\lambda}{1+\lambda},
 \qquad J\ge (1+\lambda)y+\frac{\lambda}{1+\lambda}\ge2\sqrt{\lambda y}.
\]

This proves~\eqref{desiredgain}, with
\[
           (T-\Delta)^2+J^2-T^2\ge(8-2T)\Delta+\Delta^2>0 .
\]
Hence any positive correction gives strict inequality after rotation.

\begin{proof}[Conclusion of the proof of Proposition~\ref{finite}]
Sections~\ref{six} and~\ref{seven} give $W>\Lambda$. In the last family $W\ge\Lambda$, strictly if $q>0$. Apply Lemma~\ref{work}.

Suppose $q=0$, $L_2\ne C$ and $R_3\ne D$. In the current labelling the largest cut norm $m_L$ on $T_L$ is strictly below one, even after rotation. Since $\len T_L\ge|C-L_2|>0$, Lemma~\ref{work} applied separately gives
\[
 \Lambda\le W\le\len T_K+m_L\len T_L+\len T_R
               <\len T_K+\len T_L+\len T_R .
\]
Under the reflection of Section~\ref{forces}, this uses the original $T_R$ and $R_3\ne D$.
\end{proof}

\par\endgroup
\section{The equality cases}\label{equality}
Proposition~\ref{bound} excludes equality for three pairwise disjoint hulls. In Figure~\ref{fig:hulls}(a) the segment touches the hull of the tree at $M$ without meeting the tree. We show that, up to symmetry, this is the only possible hull contact between positive-length components at equality.

First suppose $E$ is compact, of length $\Lambda$, with at most three components, all of positive length. Section~\ref{eqsets} treats isolated points and nonclosed barriers. Returning to Section~\ref{corners}, we now write $d=1/\sqrt2$ for the half-diagonal, so $\Lambda=2d+\kappa$. Recall the forces
\[
             f=e/2-tm,\qquad g=-e/2-tm,\qquad t=\sqrt3/2 .
\]

\newpage

\begin{figure}[!htbp]
\centering
\begin{tikzpicture}[x=2cm,y=2cm,font=\small,line join=round]
 \foreach \i in {0,1}{
  \begin{scope}[shift={(\i*3.46,0)}]
   \coordinate (A) at (0,-1); \coordinate (D) at (0,1);
   \coordinate (B) at (1,0); \coordinate (C) at (-1,0);
   \coordinate (J) at ({1/sqrt(3)},0);
   \fill[inkK!14] (A)--(B)--(D)--cycle;
   \draw[frameQ] (A)--(B)--(D)--(C)--cycle;
   \draw[inkK!60,line width=.45pt] (A)--(D);
   \draw[barrier,inkK] (A)--(J)--(D) (J)--(B);
   \node[right,inner sep=2pt] at (B) {$B$};
   \node[left,inner sep=2pt] at (C) {$C$};
   \node[above,inner sep=1pt] at (D) {$D$};
   \node[below right,inner sep=1.3pt] at (A) {$A$};
   \foreach \x in {-1,0,1}{
     \draw[black!52,densely dotted] (\x,{abs(\x)-1})--(\x,-1.37);
   }
   \draw[->,thin] (-1.14,-1.37)--(1.31,-1.37) node[right,inner sep=1pt] {$m$};
   \draw[barrier,inkK,line width=2pt] (0,-1.37)--(1,-1.37);
   \ifnum\i=0
    \draw[barrier,inkR] (C)--(0,0);
    \fill[inkR] (0,0) circle(1.6pt);
    \node[below left,inner sep=1.7pt] at (0,0) {$M$};
    \draw[barrier,inkR,line width=2pt] (-1,-1.37)--(0,-1.37);
    \node at (0,-1.99) {(a) A barrier};
   \else
    \draw[black!52,densely dotted] (-.5,.4)--(-.5,-1.37);
    \draw[barrier,inkR] (C)--(-.5,0);
    \draw[barrier,inkL] (-.5,.4)--(0,.4);
    \draw[barrier,inkR,line width=2pt] (-1,-1.37)--(-.5,-1.37);
    \draw[barrier,inkL,line width=2pt] (-.5,-1.37)--(0,-1.37);
    \draw[guide] (-.744,.90)--(-.042,-1.05);
    \draw[thin] (-.5,-1.43)--(-.5,-1.31);
    \node[below,inner sep=3pt] at (-.5,-1.37) {$c$};
    \node at (0,-1.99) {(b) A line escapes};
   \fi
   \foreach \x/\lab in {-1/-d,0/0,1/d}{
    \draw[thin] (\x,-1.43)--(\x,-1.31);
    \node[below,inner sep=3pt] at (\x,-1.37) {$\lab$};
   }
  \end{scope}
 }
\end{tikzpicture}
\caption{The square is turned so that $m$ points to the right. In (a) the two projections meet at zero. In (b) translating half of $CM$ preserves the total length and the projection onto $m$. Two intervals now meet at $c=-d/2$, but the dashed line misses all three components.}\label{fig:zero}
\end{figure}
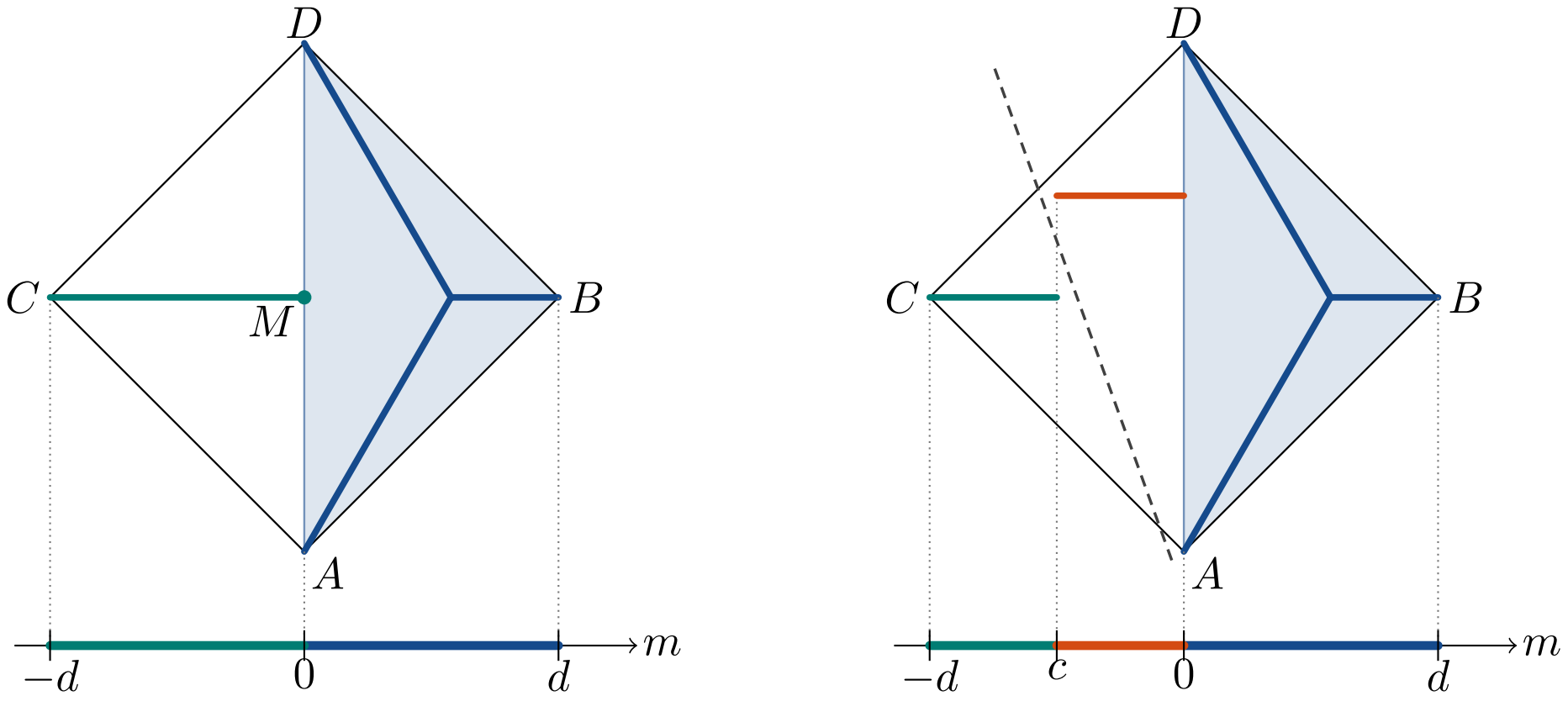

\begingroup
\setlength{\parskip}{3pt plus 1pt minus 1pt}
\begin{lemma}\label{widthrigid}
If the width of a compact component in a unit direction equals its length, the component is a segment parallel to that direction.
\end{lemma}
\begin{proof}
Choose $X,Y$ attaining the extreme projections. Their distance lies between the width and the length, hence equals both. For any $Z$ in the component, the tripod estimate in Section~\ref{trees} gives a junction $J$ with
\[
       |X-Y|\le |X-J|+|J-Y|\le |X-J|+|J-Y|+|J-Z|\le |X-Y| .
\]
Thus $Z=J\in XY$. Connectedness gives all of $XY$, parallel to the given direction since projection preserves its length.
\end{proof}

\subsection{A component containing opposite corners}\label{eqopposite}
Suppose $A,D\in E_K$. Let $w_i$ be the projection widths along $m$. By~\eqref{diagwidth},
\[
             \Lambda=\Hone(E)\ge\kappa+\sum_i w_i\ge\kappa+2d=\Lambda .
\]
Hence $k=\kappa+w_K$, and all other components are segments parallel to $m$ by Lemma~\ref{widthrigid}. Since $w_K\ge2d-\kappa>0$, all projection intervals have positive length and tile $[-d,d]$ end to end. Where can consecutive intervals meet?

We show below that at a shared endpoint the hulls must touch on a common supporting line. If the line met each hull in just one point, that point would belong to both components, a~contradiction.

\begin{lemma}\label{oneface}
Let $P,N$ be any points of $E_K$ maximizing and minimizing $m\cdot X$, respectively. Then
\begin{equation}\label{extremegap}
                    |e\cdot(P-N)|=d .
\end{equation}
At either extreme level different from zero the supporting line meets $K$ in a single point.
\end{lemma}
\begin{proof}
Apply Lemma~\ref{span} to $A,D,P,N$. The split $AD\mid PN$ would give $k\ge2d+w_K>\kappa+w_K$ by Section~\ref{simple}. For $AP\mid DN$, let $U,V$ be the respective junctions. The work in~\eqref{diagwidth} equals $k$, so equality holds on each edge in Lemma~\ref{work}. Thus for some $\alpha,\beta,\gamma\ge0$,
\[
 U-A=\alpha(te+m/2),\quad D-V=\beta(te+m/2),\quad
 V-U=\gamma(te-m/2).
\]
The last direction is the force sum at $D,N$. Equating the sum of the displacements to $2de$ gives $\gamma=\alpha+\beta$ and $2t\gamma=2d$. The arms to $P,N$ have zero $e$-component, so $e\cdot(N-P)=e\cdot(V-U)=d$. The split $AN\mid DP$ reverses the sign.

Fix $N$. By~\eqref{extremegap}, distinct values of $e\cdot P$ would differ by $2d$, forcing the two points to be $A,D$. Both have $m$-coordinate zero. Thus $P$ is unique at a nonzero extreme level, and similarly for $N$. Passing to $K$ preserves uniqueness, since a convex combination at an extreme level uses only points at that level.
\end{proof}

At a common endpoint $c$, group the components by whether their intervals lie to its left or right. The hulls of the two groups must meet, since a strictly separating line would cross $Q$ and miss $E$. They can meet only on $m\cdot X=c$. On either side only the component whose interval has endpoint $c$ contributes to this face.

If $c\ne0$, both faces are singletons by Lemma~\ref{oneface} and the direction of the other segments. Each component attains its extreme projection by compactness. The two components would therefore share a point. Only $c=0$ remains, where the face of $K$ can be the full diagonal $AD$.

Three intervals require two distinct common endpoints (Figure~\ref{fig:zero}(b)). A single interval $[-d,d]$ forces $P=B$ and $N=C$, contradicting~\eqref{extremegap} since $e\cdot(B-C)=0$.

Thus the intervals are $[-d,0]$ and $[0,d]$. The other component is a segment parallel to $m$ of length $d$ through $B$ or $C$, the unique points at levels $\pm d$. It is therefore $BM$ or $CM$. By symmetry we have $DM$ and a component of length $d+\kappa$ containing $A,B,C$.
\par\endgroup

\newpage

\begin{lemma}\label{tripodrigid}
A compact connected set containing $A,B,C$ and of length $d+\kappa$ is $AS\cup BS\cup CS$.
\end{lemma}
\begin{proof}
The balanced unit forces $-e,-g,f$ at $A,B,C$ give work $d+\kappa$. This is the minimum tripod length by Lemmas~\ref{span} and~\ref{work}. Equality puts the junction at $S$, the intersection of the lines through $A,B$ in directions $e,g$, respectively.

For any further point $X$ in the set, Lemma~\ref{span} gives a tree spanning $A,B,C,X$ of length at most $d+\kappa$. Prune to the three corners and straighten the paths from their junction. The resulting tripod already costs $d+\kappa$, so the discarded branch has zero length and each path lies on its straight segment. Thus $X$ belongs to the tripod. Connectedness forces every arm to be present, since deleting $S$ or any interior point of an arm disconnects the corners.
\end{proof}

\subsection{A component containing just two adjacent corners}\label{eqadj}
Suppose no component contains opposite corners. By symmetry take $A,B\in E_K$. If $C,D$ are together, Section~\ref{simple} gives $1+\sqrt3>\Lambda$. Thus $C\in E_L$, $D\in E_R$. Section~\ref{corners} gives the same strict bound if $L$ meets $R$. Two hulls must meet by Proposition~\ref{bound}, so after reflection if necessary take $q_1\in K\cap L$.

Write $h=\max_{X\in K\cup L}e\cdot X$. The estimate~\eqref{reach} and projection onto $e$ give
\[
                   k+l\ge\kappa+h,\qquad r\ge 2d-h .
\]
Both bounds are sharp since they sum to $\Lambda$. Thus $h<2d$ as $r>0$. The projection of $E_R$ contains $(h,2d]$ and by compactness also $h$. Its width is therefore $2d-h=r$, so Lemma~\ref{widthrigid} gives the segment $E_R$ from $he$ to $D$.

\subsubsection*{If $L$ reaches level $h$}
Choose $P\in E_L$ with $e\cdot P=h$. The two minimizing tripods in~\eqref{reach} have forces
\[
\begin{array}{c|ccc@{\qquad}c|ccc}
 \text{point}&A&B&q_1&\text{point}&C&P&q_1\\
 \text{force}&-e&-g&f&\text{force}&g&e&-f
\end{array}
\]
Each triple balances. The forces at $q_1$ cancel, giving total work $\kappa+h=k+l$. Each tripod has length at least its work and at most the corresponding component length. Hence equality holds throughout.

\begingroup
\setlength{\parskip}{3pt plus 1pt minus 1pt}
Fix either tripod and let $w$ be the force at $q_1$. The component and its hull project onto the same interval along $w$, so some point $q'$ of the component satisfies $w\cdot q'=w\cdot q_1$. Replacing $q_1$ by $q'$ preserves the work, forcing equality for the new minimizing tripod.

Before and after replacement, the two fixed endpoints and their nonparallel forces determine the same junction $J$. The last arm has direction $w$ or zero length, so its projection determines its endpoint uniquely as
\[
                  J+\bigl(w\cdot(q_1-J)\bigr)w .
\]
Thus $q'=q_1$. Applying this to both components gives $q_1\in E_K\cap E_L$, a contradiction.

\subsubsection*{If $L$ falls short of level $h$}
If $R$ missed $\conv(K\cup L)$, a separating line would miss $E$ and meet $Q$. Their only possible contact is $he$, since $e\cdot X\ge h$ on $R$ and $e\cdot X\le h$ on $\conv(K\cup L)$. Only points of $K$ can contribute to a convex combination at this level, so $he\in K\cap R$.

Reflection in $x=1/2$ interchanges $C$ and $D$ and hence the roles of $L$ and $R$. Since the images of $K$ and $R$ meet, the same projection argument forces the image of $E_L$ to be a segment from $D$ along $DA$. In the original square, $L=E_L$ is therefore a segment from $C$ along $CB$. Since $q_1\in L$, we have $C-q_1\parallel m$. Neither $C$ nor $D$ lies in $K$, by extremality and disjointness from $E_K$. Hence $C-q_1\ne0$.

Choose $P\in E_K$ with $e\cdot P=h$. In the proof of~\eqref{reach} following Lemma~\ref{chord}, $q_0$ was nearest to $C$ in $K$, and pruning length $\eta$ gave a chord point $q$ with $|q-q_0|\le\eta$. To apply the strict part of Lemma~\ref{chord}, we show that $C-q$ has the same direction as $C-q_1$. Indeed,
\[
\begin{aligned}
 \kappa+h=k+l
 &\ge \len T+\eta+|C-q_1|\\
 &\ge \len T+\eta+|C-q_0|\\
 &\ge \len T+|C-q|\ge\kappa+h .
\end{aligned}
\]
Equality throughout gives $q_1=q_0$ by uniqueness of the nearest point. Equality in $|C-q|\le |C-q_0|+|q_0-q|\le |C-q_0|+\eta$ makes $C-q$ a positive multiple of $C-q_1$, even if $\eta=0$. Since $T\subset K$ contains neither $C$ nor $D$, the strict part of Lemma~\ref{chord} contradicts the final equality.

\par\endgroup
\subsection{Which points can be omitted?}\label{eqsets}
\begin{proof}[Conclusion of the proof of Theorem~\ref{main}]
Let $E$ satisfy the hypotheses with $\Hone(E)=\Lambda$. By Section~\ref{trees}, $\overline E$ has the same length and at most three components. Singleton components are isolated because the remaining components form a finite union of compact sets. Discarding these points leaves a barrier (see also Jones~\cite[Theorem~4.1]{JonesThesis}). Indeed, a line meeting $Q$ but missing the remaining compact set could be translated slightly to avoid the discarded points as well, translating inwards for a supporting line.

A connected set of zero length is a singleton since length bounds diameter. The compact case thus leaves $\mathcal B$ up to symmetry. Its two components allow at most one discarded point $P$, which belongs to $E$ by isolation.

For each $X\in\mathcal B\setminus\{M\}$ choose a line meeting $\mathcal B$ only at $X$. On $AS$ and $DM\setminus\{M\}$ use constant $x+y$. Its ranges on $AS$, the arms $SB,SC$, and $MD$ are respectively $[0,2s]$, $[2s,1]$ and $[1,2]$, with level $2s$ attained only at $S$. On $SB,SC$ away from $S$ use constant $x-y$, which varies strictly along each arm, has opposite signs there and vanishes on $AS,DM$.

If the line contains $P$, rotate it slightly about $X$. By compactness it still misses all segments disjoint from $X$ and remains transverse to every incident segment, even at $S$. Thus the line can avoid $P$ as well, forcing $X\in E$.

Conversely, every line through $M$ meets $BS\cup CS$ by Section~\ref{intro}. Omitting $M$ leaves $DM\setminus\{M\}$ connected, so either choice gives two components. Adding any point of $Q\setminus\mathcal B$ gives a third. Both operations preserve length.
\end{proof}

\clearpage

\setlength{\parskip}{.13\baselineskip plus .6pt minus .6pt}
\linespread{.96}\selectfont
\section{Further questions}\label{questions}
\enlargethispage{.95\baselineskip}
Does a fourth component allow a shorter barrier? Two difficulties arise in trying to extend Lemma~\ref{witness}. Suppose a hull $K$ meets the convex hull of the other three. This condition alone does not imply that $K$ meets a segment joining two of them. A convex combination representing the point of intersection may require a point from each of the three hulls.

There are also more ways to separate the components. With three components a separating line must isolate one of them. Of the seven partitions of four components into two nonempty groups, four isolate a single component and three divide the components into two pairs. In each case the hulls of the two groups must meet.

For three pairwise disjoint hulls, the collinear triples in Lemma~\ref{witness} allowed us to reduce the problem to a length estimate for three trees. The seven intersection conditions may provide a starting point for the four-component case. It remains to determine whether $\Lambda$ is still a lower bound when a fourth component is allowed, and more generally when the number of components is unrestricted. The ultimate goal is to determine the infimum of the lengths of all interior barriers for the unit square and, if it is attained, to characterize the shortest ones.

\subsubsection*{Formal verification}
All theorems, propositions, lemmas and corollaries stated in this paper have been formally verified in Lean~4.

\subsubsection*{Use of artificial intelligence}
In interactive sessions with the author, OpenAI's ChatGPT and Codex proposed mathematical statements and developed proofs, including the force assignments, the rotation argument and the classification of minimizers. They also searched the literature, explored possible counterexamples, drafted and revised the text, prepared the figures and generated the Lean~4 formalization.

The author chose the three-component problem and guided the development of the proof. The author also directed the writing and revision of the paper, shaping the order of the arguments and the choice of examples and figures. The author has reviewed the entire manuscript and understood not all of the arguments. Comments, corrections, and discussion are welcome.

\setlength{\parskip}{0pt}
\renewcommand{\bibliofont}{\small}


\begin{thebibliography}{10}
\setlength{\itemsep}{.6pt}
\addtolength{\baselineskip}{-.6pt}
\bibitem{JonesThesis}
R.~E.~D.~Jones,
\emph{Linear measure and opaque sets},
Ph.D. thesis, Iowa State University, Ames, Iowa, 1962,
\href{https://doi.org/10.31274/rtd-180815-2223}{doi:10.31274/rtd-180815-2223}.

\bibitem{Kawohl}
B.~Kawohl,
\emph{Some nonconvex shape optimization problems},
in \emph{Optimal Shape Design}, Lecture Notes in Math. \textbf{1740},
Springer, Berlin, 2000, \href{https://doi.org/10.1007/BFb0106741}{7--46}.

\bibitem{DJ}
A.~Dumitrescu and M.~Jiang,
\emph{The opaque square},
\arxivref{1311.3323} (2013).

\bibitem{DJT}
A.~Dumitrescu, M.~Jiang and C.~D.~T\'oth,
\emph{Computing opaque interior barriers \`a la Shermer},
in \emph{Approximation, Randomization, and Combinatorial Optimization. Algorithms and Techniques},
LIPIcs \textbf{28} (2014), \href{https://doi.org/10.4230/LIPIcs.APPROX-RANDOM.2014.128}{128--143}.

\bibitem{FMP}
V.~Faber, J.~Mycielski and P.~Pedersen,
\emph{On the shortest curve which meets all the lines which meet a circle},
Ann. Polon. Math. \textbf{44} (1984), \href{https://doi.org/10.4064/ap-44-3-249-266}{249--266}.

\bibitem{Jones}
R.~E.~D.~Jones,
\emph{Opaque sets of degree $\alpha$},
Amer. Math. Monthly \textbf{71} (1964), \href{https://doi.org/10.2307/2312596}{535--537}.

\bibitem{KMOP}
A.~Kawamura, S.~Moriyama, Y.~Otachi and J.~Pach,
\emph{A lower bound on opaque sets},
Comput. Geom. \textbf{80} (2019), \href{https://doi.org/10.1016/j.comgeo.2019.01.002}{13--22}.

\bibitem{KP}
M.~Kiderlen and F.~Pausinger,
\emph{Explicit lower bounds for opaque sets of unit square and unit disc},
Acta Math. Hungar. \textbf{178} (2026), \href{https://doi.org/10.1007/s10474-026-01606-x}{289--303}.

\bibitem{Wang}
Y.~Wang,
\emph{Interior barriers of the unit square have length greater than 2.3001},
preprint, 25 December 2026,
\href{https://hexagonmath.org/pdf/2612.07588}{Hexagon 2612.07588}.

\bibitem{PBTW}
J.~S.~Provan, M.~Brazil, D.~Thomas and J.~F.~Weng,
\emph{Minimum opaque covers for polygonal regions},
\arxivref{1210.8139} (2012).

\bibitem{Mantis}
Mantis Discovery,
\emph{Sharp reach bounds and quantitative localization for opaque sets},
Zenodo preprint, version~1, 19 October 2026,
\href{https://doi.org/10.5281/zenodo.23484629}{doi:10.5281/zenodo.23484629}.

\bibitem{IT}
A.~O.~Ivanov and A.~A.~Tuzhilin,
\emph{The length of a minimal tree with a given topology: generalization of Maxwell formula},
\arxivref{1101.2117} (2011).

\bibitem{Fremlin}
D.~H.~Fremlin,
\emph{Spaces of finite length},
Proc. London Math. Soc. (3) \textbf{64} (1992), \href{https://doi.org/10.1112/plms/s3-64.3.449}{449--486}.

\bibitem{Swanepoel}
K.~J.~Swanepoel,
\emph{Outer linear measure of connected sets via Steiner trees},
Real Anal. Exchange \textbf{46} (2021), \href{https://doi.org/10.14321/realanalexch.46.1.0207}{207--232},
\arxivref{1908.02230}.
\end{thebibliography}
\end{document}